%% file: main.tex
\documentclass[a4paper,11pt,bibliography=totoc]{scrartcl}

\usepackage[utf8]{inputenc}

\usepackage{pst-node}
\usepackage{tikz-cd}
\usetikzlibrary{decorations.markings}
\tikzset{
    vtx/.style={circle,fill,inner sep=1.3pt},
    wvtx/.style={circle,draw,fill=white,inner sep=1.3pt},
    mid/.style={postaction={decorate},decoration={markings,mark=at position 0.55 with {\arrow{stealth}}}},
    lp/.style={mid,min distance=5mm,looseness=9},
    lpl/.style={lp,out=145,in=215},
    lpr/.style={lp,out=35,in=-35},
    lpu/.style={lp,out=125,in=55},
    lpd/.style={lp,out=-55,in=-125},
    cg/.style={baseline={([yshift=-0.5ex]current bounding box.center)},every node/.style={font=\scriptsize},every label/.style={font=\scriptsize}},
}
\usepackage{wrapfig}
\usepackage{caption}

\usepackage{amsmath,amssymb}

\usepackage{amsthm}

\usepackage{dsfont}

\usepackage{mathtools}

\usepackage{mathrsfs}

\usepackage[new]{old-arrows}

 \usepackage{todonotes}

\usepackage[
backend=biber,
style=alphabetic,
sorting=nyt,
backref=true
]{biblatex}

\DefineBibliographyStrings{english}{%
  backrefpage = {p.},%
  backrefpages = {pp.},%
}

 \usepackage {hyperref}
 \hypersetup{
    colorlinks=true,
    linkcolor=blue,
    filecolor=magenta,
    urlcolor=cyan,
    citecolor=magenta,
    pdftitle={Independent Words are Freely Separated},
    pdfpagemode=FullScreen,
    }

\usepackage{MnSymbol}

\usepackage{placeins} %

\usepackage{etoolbox} %

\usepackage[legalpaper, a4paper,
margin=1in]{geometry}

\usepackage{graphicx} %

\numberwithin{equation}{section}
\newtheorem{theorem}[equation]{Theorem}
\newtheorem*{theorem*}{Theorem}
\newtheorem{corollary}[equation]{Corollary}

\newtheorem{lemma}[equation]{Lemma}
\newtheorem{claim}[equation]{Claim}
\newtheorem{proposition}[equation]{Proposition}
\theoremstyle{definition}
\newtheorem{definition}[equation]{Definition}
\newtheorem{example}[equation]{Example}
\newtheorem{remark}[equation]{Remark}
\theoremstyle{plain}
\newtheorem{conjecture}[equation]{Conjecture}
\newtheorem{observation}[equation]{Observation}

\DeclareMathOperator{\E}{\mathbb{E}}
\DeclareMathOperator{\F}{\mathbb{F}}
\DeclareMathOperator{\FF}{\mathbf{F}}

\newcommand{\n}{{n}}
\DeclareMathOperator{\Q}{\mathbb{Q}}
\DeclareMathOperator{\R}{\mathbb{R}}
\newcommand{\RR}{R} %

\DeclareMathOperator{\Z}{\mathbb{Z}}

\DeclarePairedDelimiterX{\inner}[1]{\langle}{\rangle}{#1}
\DeclarePairedDelimiterX{\brackets}[1]{[}{]}{#1}
\DeclarePairedDelimiterX{\braces}[1]{\{}{\}}{#1}
\DeclarePairedDelimiterX{\prn}[1]{(}{)}{#1}
\DeclarePairedDelimiterX{\abs}[1]{|}{|}{#1}
\DeclarePairedDelimiterX{\norm}[1]{||}{||}{#1}

\newcommand{\defeq}{\overset{\mathrm{def}}{=\joinrel=}}
\newcommand{\one}{ \mathds{1} }
\robustify{\underset}

\def\multiset#1#2{\ensuremath{\left(\kern-.3em\left(\genfrac{}{}{0pt}{}{#1}{#2}\right)\kern-.3em\right)}}

\newcommand{\MOCC}{\mathcal{MOCC}(\FF)} %

\newcommand{\Crit}{\textup{Crit}}
\def\leff{\overset{*}{\le}}
\def\lealg{\le_{\textup{alg}}}

\def\Decompalg{\textup{Decomp}_{\textup{alg}}}
\newcommand{\Dep}{\textup{Dep}}
\def\alg{\textup{alg}}

\newcommand{\conj}{\textup{conj}}
\newcommand{\rk}{\operatorname{rk}}
\newcommand{\cl}{\operatorname{cl}}
\newcommand{\Hom}{\textup{Hom}}
\newcommand{\SL}{\mathrm{SL}}

\newcommand{\alphaSimUHomFSn}{\alpha\sim \Unif(\Hom(\FF, S_\n))}
\newcommand{\alphaSimUHomFG}{\alpha\sim \Unif(\Hom(\FF, G))}

\newcommand{\Cov}{\operatorname{Cov}}
\newcommand{\sep}{\operatorname{sep}}
\newcommand{\CritSep}{\operatorname{Crit}_{\textup{sep}}}
\newcommand{\fix}{\operatorname{fix}}
\newcommand{\Unif}{\operatorname{Unif}}

\title{Independent Words are Freely Separated}
\author{Yotam Shomroni and Noam Ta Shma}
\date{December 2026}

\begin{document}

\maketitle

\begin{abstract}
Every word $w$ in a free group $\FF$ defines, for each finite group $G$, a
$G$-valued random variable, by substitution of independent, uniformly random $G$-elements in the letters.
Evidently, if two words $w_1$ and $w_2$ share no letters, they define independent variables.
We prove the converse: if $w_1$ and $w_2$ are independent for every finite $G$, then they share no letters for some basis of $\FF$, i.e.\ they are freely separated.
In fact, it suffices that $w_1$ and $w_2$ are independent in the symmetric groups $S_\n$. We show that, for all large enough $n$, the correlation between the events of $w_i$ fixing a specific point is non-negative, and positive unless the words are freely separated.
We also prove further generalizations.

The proof uses the asymptotics of the right M\"obius inversion, developed by Puder--Parzanchevski, and algebraic extensions.
\end{abstract}

\tableofcontents

\section{Introduction}\label{sec_intro}

Every word $w$ in a free group $\FF$ defines, for every finite group $G$, a $G$-valued random variable, by substitution of independent, uniformly random $G$-elements in the letters, or equivalently, by evaluating $\alpha(w)$ for a random homomorphism $\alphaSimUHomFG$.
Evidently, if two words $w_1$ and $w_2$ share no letters, they define (for every finite group $G$) independent $G$-valued random variables.
We prove the converse: if for every finite group $G$ the words $w_1$ and $w_2$ define independent random variables, then there is a basis of $\FF$ in which $w_1$ and $w_2$ share no letters.

In fact, it suffices that $w_1$ and $w_2$ are independent in the symmetric groups $S_\n$. We show that, for large enough $n$, the correlation between the events of $w_i$ fixing a specific point in $\{1,\ldots, n\}$ is non-negative, and positive unless the words share no letters (in some basis).

Note that the assumption that $n$ is large is essential. For example, for $n\ge3$ and $\sigma\sim\Unif(S_n)$, the unnormalized correlation between the events of $x^2, x^3$ fixing the point $1$ is
\[
\Pr\prn*{\sigma^2(1)=\sigma^3(1)=1}-\Pr\prn*{\sigma^2(1)=1}\Pr\prn*{\sigma^3(1)=1}=\frac1n-\frac2n\cdot\frac2n=\frac{n-4}{n^2},
\]
which is negative for $n=3$, but positive for $n\ge5$.
Here and below, when we spell out words, the letters $x,y,z$ are distinct elements of a basis of $\FF$.

More generally, we prove that for finitely generated subgroups $H_1,\ldots,H_k\le\FF$, their images in a finite group $G$ are independent for every $G$ if and only if $H_1,\ldots,H_k$ are supported on disjoint letters (for some basis of $\FF$).

Let us now give more detailed formulations.
\begin{definition}\label{def_freely_separated}
    Let $H_1,\ldots, H_k\le \FF$ be subgroups. We say that they are \textbf{freely separated} if there is a basis of $\FF$ with disjoint subsets $Y_1,\ldots,Y_k$ such that $H_i\le\inner{Y_i}$ for each $i\le k$. Equivalently, there is a free decomposition $\FF=J_1*\cdots *J_k$ such that $H_i\le J_i$ for each $i\le k$.

    We say that words $w_1,\ldots, w_k\in \FF$ are freely separated if the subgroups $\inner{w_1},\ldots, \inner{w_k}$ are.
\end{definition}

Denote $[u,v]\defeq uvu^{-1}v^{-1}$ for $u,v\in\FF$.
For example, for $\FF=\inner{x,y,z}$, the words $w_1=(zyxyz)^2$ and $w_2=[xyz,y]$ are freely separated, as $\{xyz,y,\allowbreak zyxyz\}$ is a basis of $\inner{x,y,z}$.

From now on, $\FF$ is a free group of finite rank.
For $n\in\Z_{\ge1}$, a permutation $\sigma\in S_n$ and a point $a\in\{1,\ldots,n\}$, denote $\sigma.a\defeq\sigma(a)$.

\begin{theorem}\label{thm_two_words}
    Let $w_1,w_2\in\FF$, and for $n\in\Z_{\ge1}$, let $\alpha\sim\Unif(\Hom(\FF,S_n))$.
    Then, for every large enough $n$,
    \[
        \Pr\prn*{\alpha(w_1).1=\alpha(w_2).1=1}\ge\Pr\prn*{\alpha(w_1).1=1}\cdot\Pr\prn*{\alpha(w_2).1=1},
    \]
    with equality if and only if $w_1$ and $w_2$ are freely separated.
\end{theorem}

We deduce Theorem~\ref{thm_two_words} in Section~\ref{sec_proofs} from Theorem~\ref{main_quantitative_thm}, in which we compute an asymptotic formula for the difference between the two sides of the inequality in Theorem~\ref{thm_two_words}.

Denote by $\widehat\FF$ the profinite completion of $\FF$, which contains $\FF$.
As in \cite[Section 9.1]{RZ10}, we say that $\widehat\FF$ is the \textbf{free profinite product} of closed subgroups $L_1,\ldots,L_k\le\widehat\FF$ if for every profinite group $P$, every family of continuous homomorphisms $L_i\to P$ for $i\le k$ extends to a unique continuous homomorphism $\widehat\FF\to P$.

\begin{definition}\label{def_profinite}
    Subgroups $H_1,\ldots,H_k\le\FF$ are \textbf{profinitely freely separated} if $\widehat\FF$ is the free profinite product of closed subgroups $L_1,\ldots,L_k$ with $H_i\le L_i$ for every $i\le k$.
\end{definition}

\begin{definition}\label{def_cov}
    The \textbf{unnormalized correlation} (i.e.\ \textbf{covariance}) of real random variables $X_1,\ldots,X_k$ is
    \[
        \Cov(X_1,\ldots, X_k)\defeq \E\brackets*{\prod_{i=1}^k X_i}-\prod_{i=1}^k \E\brackets*{X_i}.
    \]
\end{definition}
For $k\ge3$, this is not a standard notion, but it vanishes if $X_1,\ldots,X_k$ are independent, as it does for $k=2$.
For events $A_1,\ldots,A_k$, denote $\Cov(A_1,\ldots,A_k)\defeq\Cov(\one_{A_1},\ldots,\one_{A_k})$.
For $n\in\Z_{\ge1}$, a subgroup $K\le S_n$ and a point $a\in\{1,\ldots,n\}$, denote the orbit of $a$ under $K$ by $K.a\defeq\{\sigma.a\mid\sigma\in K\}$. In particular, $K.a=\{a\}$ if and only if every element of $K$ fixes $a$.
Our main qualitative result refines the equivalence of free separation and independence as follows:

\begin{theorem}\label{thm_main}
Let $H_1,\ldots, H_k\le \FF$ be finitely generated subgroups. The following claims are equivalent:
\begin{enumerate}
    \item \label{claim_decomp} The subgroups $H_1,\ldots, H_k$ are freely separated.
    \item \label{claim_profinite} The subgroups $H_1,\ldots, H_k$ are profinitely freely separated.
    \item \label{claim_indep} If $G$ is a finite group and $\alphaSimUHomFG$, then $\alpha(H_1),\ldots, \alpha(H_k)$ are independent.
    \item \label{claim_uncorr} For every $n\in\Z_{\ge1}$ and $\alphaSimUHomFSn$, the events $\alpha(H_i).1=\{1\}$ for $i\le k$ are independent.
    \item \label{claim_nonpos} For infinitely many $n\in\Z_{\ge1}$, we have $\Cov(\{\alpha(H_i).1=\{1\}\}_{i=1}^k)\le 0$, where $\alphaSimUHomFSn$.
\end{enumerate}
\end{theorem}

The implications (\ref{claim_decomp})$\implies$(\ref{claim_profinite})$\implies$(\ref{claim_indep})$\implies$(\ref{claim_uncorr})$\implies$(\ref{claim_nonpos}) are evident. For completeness, we prove (\ref{claim_decomp})$\implies$(\ref{claim_profinite})$\implies$(\ref{claim_indep}) in Section~\ref{sec_applications}.
The surprising implication (\ref{claim_nonpos})$\implies$(\ref{claim_decomp}) follows from an asymptotic formula for the covariance in (\ref{claim_nonpos}), Theorem~\ref{main_quantitative_thm}.

Let us now give some context for Theorem~\ref{thm_main}, relating it to previous results of Puder--Parzanchevski and of Jaikin-Zapirain--Souza--Zalesski.

\subsubsection*{Related results}\label{subsec_related}

Theorem~\ref{thm_main} generalizes results of Puder and Parzanchevski, as we now explain.
A word $w\in\FF$ is \textbf{primitive} if it belongs to a basis of $\FF$. Following \cite[Section 1]{Puder_2014} and \cite[Section 1]{PP15}, a word $w$ is \textbf{measure preserving} on a finite group $G$ if, for $\alphaSimUHomFG$, the element $\alpha(w)$ is uniformly distributed in $G$.

For $n\in\Z_{\ge1}$ and a subgroup $K\le S_n$, denote by $\fix(K)$ the number of common fixed points of $K$ in $\{1,\ldots,n\}$, and for a permutation $\sigma\in S_n$, denote $\fix(\sigma)\defeq\fix(\inner{\sigma})$, the number of fixed points of $\sigma$.
In their seminal paper, Puder and Parzanchevski proved the following theorem, which is similar in spirit to Theorem~\ref{thm_main}.

\begin{theorem}[{\cite[Theorem 1.4$'$]{PP15}}]\label{thm_PP}
    Let $w\in\FF$, and for $n\in\Z_{\ge1}$, let $\alpha\sim\Unif(\Hom(\FF,S_n))$. The following are equivalent:
    \begin{enumerate}
        \item \label{item_PP_prim} The word $w$ is primitive.
        \item \label{item_PP_mp} For every finite group $G$, the word $w$ is measure preserving on $G$.
        \item \label{item_PP_Sn} For every $n\in\Z_{\ge1}$, the word $w$ is measure preserving on $S_n$.
        \item \label{item_PP_fix1} For every $n\in\Z_{\ge1}$, we have $\E[\fix(\alpha(w))]=1$.
        \item \label{item_PP_fix} For infinitely many $n\in\Z_{\ge1}$, we have $\E[\fix(\alpha(w))]\le1$.
    \end{enumerate}
\end{theorem}

Again, the implications (\ref{item_PP_prim})$\implies$(\ref{item_PP_mp})$\implies$(\ref{item_PP_Sn})$\implies$(\ref{item_PP_fix1})$\implies$(\ref{item_PP_fix}) are evident.
Theorem~\ref{thm_main} generalizes Theorem~\ref{thm_PP}, by the following proposition.

\begin{proposition}\label{prop_x_xw}
    Let $w\in\FF$, and let $x$ be a new letter (not in $\FF$).
    \begin{enumerate}
        \item \label{item_x_xw_sep} The words $x$ and $xw$ are freely separated in $\FF*\inner{x}$ if and only if $w$ is primitive in $\FF$.
        \item \label{item_x_xw_indep} For every finite group $G$ and $\alpha\sim\Unif(\Hom(\FF*\inner{x},G))$, the random elements $\alpha(x)$ and $\alpha(xw)$ are independent if and only if $w$ is measure preserving on $G$.
    \end{enumerate}
\end{proposition}

Proposition~\ref{prop_x_xw} extends to subgroups as well.\footnote{For a subgroup $H\le\FF$ with basis $h_1,\ldots,h_m$ and new letters $x'_1,\ldots,x'_m$, by Lemma~\ref{lemma_x_xh_sep}, the subgroups $\inner{x'_1,\ldots,x'_m}$ and $\inner{x'_1h_1,\ldots,x'_mh_m}$ of $\FF*\inner{x'_1,\ldots,x'_m}$ are freely separated if and only if $H$ is a free factor of $\FF$. By Lemma~\ref{lemma_x_xh_indep}, for a finite group $G$ and $\alpha\sim\Unif(\Hom(\FF*\inner{x'_1,\ldots,x'_m},G))$, the random tuples $(\alpha(x'_i))_{i=1}^m$ and $(\alpha(x'_ih_i))_{i=1}^m$ are independent if and only if $(\alpha(h_i))_{i=1}^m$ is uniformly distributed in $G^m$, that is, if and only if $\alpha|_H$ is uniformly distributed in $\Hom(H,G)$ (see also \cite[Definition 1.3]{PP15}).}
As we show in Proposition~\ref{prop_x_xh_cov}, for $w\in\FF$, a new letter $x$, $n\in\Z_{\ge1}$ and $\alpha\sim\Unif(\Hom(\FF*\inner{x},S_n))$, we have $\Cov(\{\alpha(x).1=1\},\{\alpha(xw).1=1\})={n^{-2}\prn*{\E[\fix(\alpha(w))]-1}}$.
Therefore, by Proposition~\ref{prop_x_xw}(\ref{item_x_xw_sep}), the implication (\ref{claim_nonpos})$\implies$(\ref{claim_decomp}) in Theorem~\ref{thm_main} implies the implication (\ref{item_PP_fix})$\implies$(\ref{item_PP_prim}) in Theorem~\ref{thm_PP}.

We now focus on the implication (\ref{claim_profinite})$\implies$(\ref{claim_decomp}) in Theorem~\ref{thm_main}.
Puder and Parzanchevski \cite{PP15}, Wilton \cite[\mbox{Corollary E}]{Wil18}, and Garrido and Jaikin-Zapirain \cite{GJ22} proved by different methods that a finitely generated subgroup $H\le\FF$ is a free factor if and only if $\widehat\FF$ is the free profinite product of the closure of $H$ and some closed subgroup.\footnote{In \cite[Theorem 1.4]{PP15}, $H$ is only assumed to be measure preserving, as defined in \cite[Definition 1.3]{PP15}. By \cite[Theorem 1.1, (c)$\implies$(b)]{GJ22}, this follows from the assumption on $\widehat\FF$. In \cite[Corollary E]{Wil18}, the result is stated in terms of the cyclic subgroups generated by a basis of $H$.}
The implication (\ref{claim_profinite})$\implies$(\ref{claim_decomp}) in Theorem~\ref{thm_main} is the analogous statement for free separation.

In \cite[Theorem 4.1]{JSZ26}, Jaikin-Zapirain, Souza and Zalesski proved a relative splitting theorem for virtually free groups, which implies a weaker form of this implication for $k=2$, in which $H_1$ and $H_2$ are only conjugate into the factors of a free decomposition $\FF=J_1*J_2$.

\subsection{The separation rank}\label{subsec_quantitative}

To describe our main quantitative result, Theorem~\ref{main_quantitative_thm}, let us define the \textbf{separation rank} of finitely generated subgroups $H_1,\ldots,H_k\le\FF$, in the spirit of the primitivity rank (defined below) that was defined by Puder \mbox{\cite[Definition 1.8]{Puder_2014}}.

\begin{definition}\label{def_sep}
    The \textbf{separation rank} of finitely generated subgroups $H_1,\ldots, H_k\le \FF$ is
    \begin{equation}
        \sep(H_1,\ldots, H_k)\defeq \min\braces*{\rk(J)\middle|
        \begin{array}{ll}
             & H_1,\ldots, H_k\le J\le \FF ,\textup{ and } H_1,\ldots, H_k\\
             &
        \textup{are \textbf{not} freely separated in }J
        \end{array}
        },
        \label{eq_def_sep_rank}
    \end{equation}
    where the minimum of the empty set is defined as $\infty$.
    For words $w_1,\ldots, w_k\in\FF$, we also define $\sep(w_1,\ldots, w_k)\defeq \sep(\inner{w_1},\ldots, \inner{w_k})$.
\end{definition}

We show in Corollary~\ref{cor_separated_in_J} that whenever $H_1,\ldots, H_k$ are freely separated in $\FF$, they are also freely separated in every $J\le \FF$ containing them, so
$H_1,\ldots, H_k$ are freely separated if and only if
$\sep(H_1,\ldots, H_k)=\infty$.

We also define the set of \textbf{critical non-separating subgroups}
$\CritSep(H_1,\ldots, H_k)$
as the set of subgroups $J\le \FF$ that achieve the minimum in \eqref{eq_def_sep_rank}.
We show in Lemma~\ref{lemma_critsep} that $\CritSep(H_1,\ldots, H_k)$ is finite.
For words $w_1,\ldots,w_k\in\FF$, we also denote $\CritSep(w_1,\ldots,w_k)\defeq\CritSep(\inner{w_1},\ldots,\inner{w_k})$.

\begin{theorem}
    \label{main_quantitative_thm}
    Let $H_1,\ldots, H_k\le \FF$ be finitely generated subgroups.
    Then, as $n\to\infty$, for $\alpha\sim\Unif(\Hom(\FF,S_n))$, we have
    \[\Cov(\{\alpha(H_i).1=\{1\}\}_{i=1}^k) = \abs{\CritSep(H_1,\ldots, H_k)}\cdot n^{-\sep(H_1,\ldots, H_k)}\cdot\prn*{1+O\prn*{n^{-1}}},\]
    where $n^{-\infty}\defeq0$.
    In particular, $\Cov(\{\alpha(H_i).1=\{1\}\}_{i=1}^k)>0$ for every large enough $n$, unless $H_1,\ldots, H_k$ are freely separated.
\end{theorem}

Table~\ref{table_examples} lists examples.
Note that in every example, in accordance with Theorem~\ref{main_quantitative_thm}, the leading term of the covariance is $\abs{\CritSep(w_1,w_2)}\,n^{-\sep(w_1,w_2)}$.

\begin{table}[ht]
\centering
\renewcommand{\arraystretch}{1.3}
\begin{tabular}{llll}
$w_1$ & $w_2$ & $\CritSep(w_1,w_2)$ & $\Cov(\{\alpha(w_i).1=1\}_{i=1}^2)$\\
\hline
$x^2$ & $x^3$ & $\{\inner{x}\}$ & $\frac{n-4}{n^2}$\\
$x$ & $yxy^{-1}$ & $\{\inner{x,y}\}$ & $\frac{1}{n^2}$\\
$yxy^{-1}$ & $xyx^{-1}$ & $\{\inner{x,y}\}$ & $\frac{n-2}{n^2(n-1)}$\\
$[x,y]$ & $[x,z]$ & $\{\inner{x,y,z},\inner{x,yz^{-1},yxy^{-1}}\}$ & $\frac{2(n-2)}{n^2(n-1)^2}$\\
$(zyxyz)^2$ & $[xyz,y]$ & $\emptyset$ & $0$
\end{tabular}
\caption{The critical non-separating subgroups and the exact covariance, for $n\ge4$ and $\alpha\sim\Unif(\Hom(\FF,S_n))$.}
\label{table_examples}
\end{table}

Theorem~\ref{main_quantitative_thm} implies the implication (\ref{claim_nonpos})$\implies$(\ref{claim_decomp}) in Theorem~\ref{thm_main}.
Moreover, Theorem~\ref{main_quantitative_thm} generalizes the following result from \cite{PP15}.

Following \cite[Definition 1.7]{PP15}, the \textbf{primitivity rank} of a finitely generated subgroup $H\le\FF$ is $\pi(H)\defeq\min\{\rk(J)\mid H\le J\le\FF\textup{, and }H\textup{ is not a free factor of }J\}$, where the minimum of the empty set is $\infty$, and $\Crit(H)$ denotes the set of subgroups $J$ that achieve this minimum.

\begin{theorem}[{\cite[Theorem 1.8]{PP15}}]\label{thm_PP_quantitative}
    Let $H\le\FF$ be a finitely generated subgroup.
    Then, as $n\to\infty$, for $\alpha\sim\Unif(\Hom(\FF,S_n))$, we have
    \[
        \E[\fix(\alpha(H))]=n^{1-\rk(H)}+\prn*{\abs{\Crit(H)}+O\prn*{n^{-1}}}n^{1-\pi(H)},
    \]
    where $n^{1-\infty}\defeq0$.
\end{theorem}

Indeed, let $H\le\FF$ be a subgroup with basis $h_1,\ldots,h_m$, let $x'_1,\ldots,x'_m$ be new letters, and denote $\FF'\defeq\inner{x'_1,\ldots,x'_m}$ and $H'\defeq\inner{x'_1h_1,\ldots,x'_mh_m}$.
In Section~\ref{sec_applications}, we deduce Theorem~\ref{thm_PP_quantitative} for $H$ from Theorem~\ref{main_quantitative_thm} for the subgroups $\FF'$ and $H'$ of $\FF*\FF'$, using Proposition~\ref{prop_x_xh_cov}, which expresses their covariance by $\E[\fix(\alpha(H))]$, and Lemma~\ref{lemma_sep_pi}, by which $\sep(\FF',H')=m+\pi(H)$ and $\abs{\CritSep(\FF',H')}=\abs{\Crit(H)}$.

\subsubsection*{Conjugacy classes}\label{subsec_conj}
We also prove an analogue of Theorem~\ref{thm_main} for conjugacy classes.
Note that for $w\in \FF$, the distribution of $w$ in a finite group $G$ (under a random $\alphaSimUHomFG$) is conjugation-invariant.
For a group $G$ and $g\in G$, denote the conjugacy class of $g$ by $g^G$.

\begin{theorem}\label{thm_conj}
Let $w_1, w_2 \in \FF$. The following claims are equivalent:
\begin{enumerate}
    \item \label{claim_conj_decomp} There is a free decomposition $\FF = J_1 * J_2$ such that $w_1$ is conjugate into $J_1$ and $w_2$ is conjugate into $J_2$.
    \item \label{claim_conj_indep} For every finite group $G$ and $\alphaSimUHomFG$, the random conjugacy classes $\alpha(w_1)^G$ and $\alpha(w_2)^G$ are independent.
    \item \label{claim_conj_uncorr} For every $n\in\Z_{\ge1}$ and $\alphaSimUHomFSn$, we have $\Cov(\fix(\alpha(w_1)),\fix(\alpha(w_2)))=0$.
    \item \label{claim_conj_nonpos} For infinitely many $n\in\Z_{\ge1}$, we have $\Cov(\fix(\alpha(w_1)),\fix(\alpha(w_2)))\le0$, where $\alphaSimUHomFSn$.
\end{enumerate}
\end{theorem}
As before, this can be generalized to arbitrarily many conjugacy classes of subgroups (instead of two conjugacy classes of words), where the count of the fixed points of permutations is replaced by the count of common fixed points of a subgroup (which, of course, is conjugation invariant). See Theorem~\ref{thm_conj_quantitative}.

In Theorem~\ref{thm_conj}, as in Theorem~\ref{thm_main}, the implications (\ref{claim_conj_decomp})$\implies$(\ref{claim_conj_indep})$\implies$(\ref{claim_conj_uncorr})$\implies$(\ref{claim_conj_nonpos}) are evident, and the implication (\ref{claim_conj_nonpos})$\implies$(\ref{claim_conj_decomp}) follows from Theorem~\ref{thm_conj_quantitative}, where we compute an asymptotic formula for the covariance.

Subgroups $K_1,\ldots,K_k$ of a free group $J$ are \textbf{conjugate in $J$ into freely separated subgroups of $J$} if $j_1K_1j_1^{-1},\ldots,j_kK_kj_k^{-1}$ are freely separated in $J$ for some $j_1,\ldots,j_k\in J$. For $J=\FF$, we say that $K_1,\ldots,K_k$ are \textbf{conjugate into freely separated subgroups}.

Like the separation rank, the conjugacy separation rank $\sep^{\conj}(H_1,\ldots,H_k)$ of non-trivial finitely generated subgroups $H_1,\ldots,H_k\le\FF$ is roughly the minimal rank of a subgroup of $\FF$ needed to show that $H_1,\ldots,H_k$ are not conjugate into freely separated subgroups.
Its definition is more cumbersome than Definition~\ref{def_sep}, so we give it later, in Definition~\ref{def_sep_conj}, together with a finite set $\CritSep^{\conj}(H_1,\ldots,H_k)$ of minimizers, in terms of the algebraic morphisms between multisets of conjugacy classes of subgroups, defined by Hanany and Puder in \cite{HP23}. We now describe the case $k=2$, and the case of cyclic subgroups.

\begin{proposition}\label{prop_sep_conj_two}
    Let $H_1,H_2\le\FF$ be non-trivial finitely generated subgroups.
    Then
    \begin{equation}\label{eq_sep_conj_two}
        \sep^{\conj}(H_1,H_2)=\min\braces*{\rk(J)\middle|
        \begin{array}{l}
            J\le\FF\textup{ and }u\in\FF\textup{ satisfy }H_1\le J\textup{ and }uH_2u^{-1}\le J,\\
            \textup{and }H_1\textup{ and }uH_2u^{-1}\textup{ are \textbf{not} conjugate in }J\\
            \textup{into freely separated subgroups of }J
        \end{array}},
    \end{equation}
    where the minimum of the empty set is $\infty$.

    Replacing $u$ by $ju$, for $j\in J$, preserves the condition in \eqref{eq_sep_conj_two}. If the minimum in \eqref{eq_sep_conj_two} is finite, then $\abs*{\CritSep^{\conj}(H_1,H_2)}$ is the number of pairs $(J,Ju)$ of a subgroup $J\le\FF$ and a coset $Ju\in J\backslash\FF$ such that $J$ and $u$ satisfy the condition in \eqref{eq_sep_conj_two} and $\rk(J)=\sep^{\conj}(H_1,H_2)$.
\end{proposition}

\begin{proposition}\label{prop_sep_conj_words}
    Let $w_1,\ldots,w_k\in\FF$ be non-trivial words.
    Then
    \begin{equation}\label{eq_sep_conj_words}
        \sep^{\conj}(\inner{w_1},\ldots,\inner{w_k})=\min\braces*{\rk(J)\middle|
        \begin{array}{l}
            J\le\FF,\ S\subseteq\{1,\ldots,k\}\textup{ with }|S|\ge2,\textup{ and}\\
            g_i\in\FF\textup{ for }i\in S\textup{ satisfy }g_iw_ig_i^{-1}\in J,\textup{ and}\\
            \inner{g_iw_ig_i^{-1}},\textup{ for }i\in S,\textup{ are \textbf{not} conjugate}\\
            \textup{in }J\textup{ into freely separated subgroups of }J
        \end{array}},
    \end{equation}
    where the minimum of the empty set is $\infty$.
\end{proposition}

By Corollary~\ref{cor_conj_infinite}, $\sep^{\conj}(H_1,\ldots,H_k)=\infty$ if and only if $H_1,\ldots,H_k$ are conjugate into freely separated subgroups. We prove Propositions~\ref{prop_sep_conj_two} and~\ref{prop_sep_conj_words} and the following theorem in Appendix~\ref{app_conj}.

\begin{theorem}\label{thm_conj_quantitative}
        Let $H_1,\ldots,H_k\le \FF$ be non-trivial finitely generated subgroups.
Then, as $n\to\infty$, for $\alpha\sim\Unif(\Hom(\FF,S_n))$, we have
\[ \Cov(\fix(\alpha(H_1)),\ldots,\fix(\alpha(H_k)))
=
\abs*{\CritSep^{\conj}(H_1,\ldots,H_k)}\cdot n^{1-\sep^{\conj}(H_1,\ldots,H_k)}\cdot\prn*{1+O\prn*{n^{-1}}},\]
where $n^{1-\infty}\defeq0$.
\end{theorem}
In particular, for every large enough $n$, the covariance is non-negative, and it is positive unless $H_1,\ldots,H_k$ are conjugate into freely separated subgroups.

Theorem~\ref{thm_conj_quantitative} implies the implication (\ref{claim_conj_nonpos})$\implies$(\ref{claim_conj_decomp}) in Theorem~\ref{thm_conj}.

\begin{example}\label{example_conj}
    Let $\FF=\inner{x,y}$.
    The words $yxy^{-1}$ and $xyx^{-1}$ are conjugate into the factors of the free decomposition $\FF=\inner{x}*\inner{y}$, so (by the implication (\ref{claim_conj_decomp})$\implies$(\ref{claim_conj_uncorr}) in \mbox{Theorem}~\ref{thm_conj}) $\Cov(\fix(\alpha(yxy^{-1})),\fix(\alpha(xyx^{-1})))=0$, where $\alpha\sim\Unif(\Hom(\FF,S_n))$, for every $n\in\Z_{\ge1}$.
    However, $yxy^{-1}$ and $xyx^{-1}$ are not freely separated (see Table~\ref{table_examples}).
\end{example}

A more standard generalization of $\Cov(X_1,X_2)$ to $k$ random variables is their joint cumulant $\kappa(X_1,\ldots,X_k)$, which we recall in Definition~\ref{def_cumulant}.
We prove the following theorem in Appendix~\ref{app_cumulants}.

\begin{theorem}\label{thm_cumulant_intro}
    Let $H_1,\ldots,H_k\le\FF$ be non-trivial finitely generated subgroups, and denote $g_1\defeq1$.
    Consider the tuples $(J,Jg_2,\ldots,Jg_k)$ of a finitely generated subgroup $J\le\FF$ and cosets $Jg_2,\ldots,Jg_k\in J\backslash\FF$ such that
    \begin{enumerate}
        \item \label{item_tuple_conj} for every $i\le k$, we have $g_iH_ig_i^{-1}\le J$, and
        \item \label{item_tuple_split} there is no free decomposition $J=J_1*J_2$ with a non-empty $S\subsetneq\{1,\ldots,k\}$ such that $g_iH_ig_i^{-1}$ is conjugate in $J$ into $J_1$ for every $i\in S$, and into $J_2$ for every $i\notin S$.
    \end{enumerate}
    Let $r$ be the minimum of $\rk(J)$ over these tuples, where the minimum of the empty set is $\infty$, and let $C$ be the number of these tuples with $\rk(J)=r$.
    Then $C$ is finite, and, as $n\to\infty$, for $\alpha\sim\Unif(\Hom(\FF,S_n))$, we have
    \[
        \kappa\prn*{\fix(\alpha(H_1)),\ldots,\fix(\alpha(H_k))}=\prn*{C+O\prn*{n^{-1}}}n^{1-r},
    \]
    where $n^{1-\infty}\defeq0$.
\end{theorem}

\subsection{Open questions}\label{subsec_open}

Alex Lubotzky asked us whether the following profinite analogue of the implication (\ref{claim_indep})$\implies$(\ref{claim_profinite}) in Theorem~\ref{thm_main} holds, and we conjecture that it does.

\begin{conjecture}\label{conj_profinite}
    Let $w_1,w_2\in\widehat\FF$, and assume that, for every finite group $G$ and a uniformly random continuous homomorphism $\alpha\colon\widehat\FF\to G$, the elements $\alpha(w_1)$ and $\alpha(w_2)$ are independent.
    Then $\widehat\FF$ is the free profinite product of closed subgroups $L_1$ and $L_2$ with $w_i\in L_i$ for $i=1,2$.
\end{conjecture}

For $w_1,w_2\in\FF$, Conjecture~\ref{conj_profinite} follows from the implication (\ref{claim_indep})$\implies$(\ref{claim_profinite}) in Theorem~\ref{thm_main} for $\inner{w_1}$ and $\inner{w_2}$, as, for every finite group $G$, restriction to $\FF$ is a bijection from the continuous homomorphisms $\widehat\FF\to G$ onto $\Hom(\FF,G)$, and as $\alpha(\inner{w_i})=\inner{\alpha(w_i)}$ for every homomorphism $\alpha$ and every $i\in\{1,2\}$.

Lubotzky also asked us about the groups $\SL_2(\F_p)$, for primes $p$.
It turns out that infinitely many such groups do not suffice to recognize whether two words are freely separated, by the following example: for infinitely many primes $p$, the words $x$ and $xy^5$ are independent in $\SL_2(\F_p)$ but not freely separated.
Indeed, for every prime $p\equiv\pm2\pmod5$, we have ${|\SL_2(\F_p)|=p(p^2-1)\not\equiv0\pmod5}$, so $g\mapsto g^5$ is a bijection of $\SL_2(\F_p)$. Hence $y^5$ is measure preserving on $\SL_2(\F_p)$, but it is not primitive in $\inner{y}$. The claim follows from Proposition~\ref{prop_x_xw}, applied to the free group $\inner{y}$.

Nevertheless, we conjecture that words $w_1,w_2\in\FF$ that are independent in $\SL_2(\F_p)$ for every prime $p$ are freely separated.

\subsection{Overview of the paper}

In Section~\ref{sec_applications}, we prove Proposition~\ref{prop_x_xw} and the claims by which Theorem~\ref{main_quantitative_thm} generalizes Theorem~\ref{thm_PP_quantitative}, prove the implications (\ref{claim_decomp})$\implies$(\ref{claim_profinite})$\implies$(\ref{claim_indep}) in Theorem~\ref{thm_main}, and show that, for the action of $\SL_2(\F_p)$ on $\F_p^2\setminus\{0\}$, the analogue of the implication (\ref{claim_nonpos})$\implies$(\ref{claim_decomp}) in Theorem~\ref{thm_main} fails.

In Section~\ref{sec_prelim}, we recall from \cite{PP15} the expected number $\Phi_{H\to J}(n)=\E[\fix(\alpha(H))]$ of common fixed points, for finitely generated subgroups $H\le J$ of $\FF$ and $\alpha\sim\Unif(\Hom(J,S_n))$, and its right M\"obius inversion $\RR$, which satisfies $\Phi_{H\to J}(n)=\sum_N\RR_{H\to N}(n)$, where $N$ runs over the \hyperref[subsec_alg_ext]{algebraic extensions} of $H$ that are contained in $J$.

In Section~\ref{sec_proofs}, we prove Theorem~\ref{main_quantitative_thm}, as in the proof of \cite[Theorem 1.8]{PP15}.
For $H\defeq\inner{H_1,\ldots,H_k}$ and $\alpha\sim\Unif(\Hom(\FF,S_n))$, we show that
\[
    n\Cov(\{\alpha(H_i).1=\{1\}\}_{i=1}^k)=\sum_{N}\RR_{H\to N}(n)-\smashoperator[r]{\sum_{(M_1,\ldots,M_k)}}\,n^{1-k}\prod_{i=1}^k\RR_{H_i\to M_i}(n),
\]
where $N$ runs over the algebraic extensions of $H$, and $M_i$ runs over the algebraic extensions of $H_i$ for every $i\le k$.

We compare the two sums by mapping every tuple $(M_1,\ldots,M_k)$ to $\inner{M_1,\ldots,M_k}$.
If $\inner{M_1,\ldots,M_k}=M_1*\cdots*M_k$, then the terms of $(M_1,\ldots,M_k)$ and of $\inner{M_1,\ldots,M_k}$ cancel: by Lemma~\ref{lemma_psi_injective}, no other tuple is mapped to $\inner{M_1,\ldots,M_k}$, and, by Proposition~\ref{prop_independent}, the two terms are equal.
By Lemma~\ref{lemma_dep}, the remaining terms of the first sum are the terms of the algebraic extensions $N$ of $H$ in which $H_1,\ldots,H_k$ are not freely separated.
We deduce Lemma~\ref{lemma_dep} from Lemma~\ref{lemma_closure}, which characterizes free separation by algebraic closures of subgroups (defined in Section~\ref{sec_prelim}).

In Appendix~\ref{app_multisets}, we recall from \cite{HP23} the generalization of the notions in Section~\ref{sec_prelim} to multisets of conjugacy classes of subgroups.
In Appendix~\ref{app_conj}, we define the conjugacy separation rank, and prove Theorem~\ref{thm_conj_quantitative} and Propositions~\ref{prop_sep_conj_two} and~\ref{prop_sep_conj_words}.
Let $\Gamma$ be the multiset of the conjugacy classes of $H_1,\ldots,H_k$.
By an expansion from \cite{HP23}, $\E[\prod_{i=1}^k\fix(\alpha(H_i))]=\sum_\sigma\RR_\sigma(n)$, where $\sigma$ runs over the algebraic morphisms from $\Gamma$, up to isomorphisms of their codomains, and $\prod_{i=1}^k\E[\fix(\alpha(H_i))]$ is the sum of $\RR_\sigma(n)$ over those $\sigma$ whose codomains have $k$ elements.
Hence the covariance in Theorem~\ref{thm_conj_quantitative} is the sum of $\RR_\sigma(n)$ over those $\sigma$ whose codomains have fewer than $k$ elements.

\subsection*{Acknowledgments} We thank Doron Puder and Alex Lubotzky for useful comments, and Andrei Jaikin-Zapirain for pointing out the relation of Theorem~\ref{thm_main} to \cite{JSZ26}.

\textbf{AI usage disclosure.} All the theorems in this paper were found and proved by the authors, without using artificial intelligence (AI). Apart from text editing, we used AI only for three peripheral remarks: two about the groups $\SL_2(\F_p)$, which are the example of the words $x$ and $xy^5$ in Section~\ref{subsec_open} and Remark~\ref{rem_SL2}, and one about the conjugacy separation rank, which is Remark~\ref{rem_sep_conj_letters}. We take full responsibility for the entire content of the paper.

\section{Proofs of the applications}\label{sec_applications}

\subsubsection*{Primitive words and free factors}\label{subsec_primitivity_proofs}

For a free group $J$ and a subgroup $H\le J$, denote $H\leff J$ if $H$ is a free factor of $J$, that is, if $J=H*C$ for some $C\le J$.
By \cite[Claim 3.9(3)]{PP15}, if $H\leff J$ and $H\le K\le J$, then $H\leff K$.

For distinct elements $h_1,\ldots,h_m\in\FF$ and new letters $x'_1,\ldots,x'_m$, denote $H\defeq\inner{h_1,\ldots,h_m}$, $\FF'\defeq\inner{x'_1,\ldots,x'_m}$ and $H'\defeq\inner{x'_1h_1,\ldots,x'_mh_m}\le\FF*\FF'$.
The following lemmas generalize Proposition~\ref{prop_x_xw}.

\begin{lemma}\label{lemma_x_xh_sep}
    The subgroups $\FF'$ and $H'$ are freely separated in $\FF*\FF'$ if and only if some basis of $\FF$ contains $h_1,\ldots,h_m$.
\end{lemma}

\begin{proof}
    We may assume that $h_i\ne1$ for every $i\le m$.
    The automorphism of $\FF*\FF'$ that fixes $\FF$ and maps $x'_i$ to $x'_ih_i$ for every $i\le m$ maps the free factor $\FF'$ onto $H'$, so $H'\leff\FF*\FF'$.
    Hence, by \cite[Claim 3.9(3)]{PP15}, if $\FF*\FF'=J_1*J_2$ with $\FF'\le J_1$ and $H'\le J_2$, then $\FF'\leff J_1$ and $H'\leff J_2$.
    Therefore $\FF'$ and $H'$ are freely separated if and only if some basis of $\FF*\FF'$ contains $x'_1,\ldots,x'_m$ and $x'_1h_1,\ldots,x'_mh_m$, or equivalently, if and only if some basis of $\FF*\FF'$ contains $x'_1,\ldots,x'_m$ and $h_1,\ldots,h_m$.
    By \cite[Claim 3.9(3)]{PP15} again, and as a basis of $\FF$ together with $x'_1,\ldots,x'_m$ is a basis of $\FF*\FF'$, this holds if and only if some basis of $\FF$ contains $h_1,\ldots,h_m$.
\end{proof}

\begin{lemma}\label{lemma_x_xh_indep}
    For every finite group $G$ and $\alpha\sim\Unif(\Hom(\FF*\FF',G))$, the tuples $(\alpha(x'_i))_{i=1}^m$ and $(\alpha(x'_ih_i))_{i=1}^m$ are independent if and only if $(\alpha(h_i))_{i=1}^m$ is uniformly distributed in $G^m$.
\end{lemma}

\begin{proof}
    The tuple $(\alpha(x'_i))_{i=1}^m$ is uniformly distributed in $G^m$ and independent of $\alpha|_{\FF}$, as $x'_1,\ldots,x'_m$ are new letters.
    Hence $(\alpha(x'_ih_i))_{i=1}^m=(\alpha(x'_i)\alpha(h_i))_{i=1}^m$ is uniformly distributed in $G^m$ too.
    Therefore the two tuples are independent if and only if their pair is uniformly distributed in $G^m\times G^m$.
    As $(a,b)\mapsto(a,ab)$ is a bijection of $G^m\times G^m$, this holds if and only if the pair of $(\alpha(x'_i))_{i=1}^m$ and $(\alpha(h_i))_{i=1}^m$ is uniformly distributed in $G^m\times G^m$, that is, if and only if $(\alpha(h_i))_{i=1}^m$ is uniformly distributed in $G^m$.
\end{proof}

For $n\in\Z_{\ge1}$ and a transitive subgroup $G\le S_n$, the distribution of $\alphaSimUHomFG$ is invariant under conjugation by $G$, so for a subgroup $H\le\FF$, every point of $\{1,\ldots,n\}$ is fixed by $\alpha(H)$ with the same probability. Hence
\begin{equation}\label{eq_fix_probability}
    \Pr(\alpha(H).1=\{1\})=\frac{\E[\fix(\alpha(H))]}{n}.
\end{equation}
\begin{proposition}\label{prop_x_xh_cov}
    Let $n\in\Z_{\ge1}$. If $G\le S_n$ is transitive and ${\alpha\sim\Unif(\Hom(\FF*\FF',G))}$, then
    \[
        \Cov\prn*{\{\alpha(\FF').1=\{1\}\},\{\alpha(H').1=\{1\}\}}=n^{-1-m}\prn*{\E[\fix(\alpha(H))]-n^{1-m}}.
    \]
\end{proposition}

\begin{proof}
    The random elements $\alpha(x'_1),\ldots,\alpha(x'_m)$ are independent, uniformly distributed in $G$, and independent of $\alpha|_{\FF}$. Hence the same holds for $\alpha(x'_1h_1),\ldots,\alpha(x'_mh_m)$.
    As $G$ is transitive, a uniformly random element of $G$ fixes $1$ with probability $1/n$. Hence $\Pr(\alpha(\FF').1=\{1\})=n^{-m}=\Pr(\alpha(H').1=\{1\})$.

    If $\alpha(x'_i)$ fixes $1$, then $\alpha(x'_ih_i)=\alpha(x'_i)\alpha(h_i)$ fixes $1$ if and only if $\alpha(h_i)$ fixes $1$.
    Therefore, as $\alpha|_{\FF'}$ is independent of $\alpha|_{\FF}$, and by the formula \eqref{eq_fix_probability} applied to $\alpha|_{\FF}$,
    \[
        \Pr(\alpha(\FF').1=\{1\},\ \alpha(H').1=\{1\})
        =\Pr(\alpha(\FF').1=\{1\})\Pr(\alpha(H).1=\{1\})
        =n^{-m}\cdot\frac{\E[\fix(\alpha(H))]}{n}.
    \]
    Thus the covariance is $n^{-1-m}\E[\fix(\alpha(H))]-n^{-m}\cdot n^{-m}$, as claimed.
\end{proof}

By \cite[Claim 3.9(1)]{PP15}, the intersection of a free factor of a free group with a subgroup is a free factor of the subgroup. The following lemma generalizes this claim. Its analogue for conjugacy classes of subgroups is \cite[Lemma 4.5]{HP23}, by which pullbacks preserve free morphisms (see Definition~\ref{def_free_alg}). The lemma follows immediately from the Kurosh subgroup theorem, by \cite[Definition 4.2.1(v), Proposition 4.2.2 and Theorem 4.3.5]{RS10}.

\begin{lemma}\label{lemma_kurosh}
    Let $L_1,\ldots,L_k$ be free groups, let $M$ be a subgroup of $L\defeq L_1*\cdots*L_k$, and denote $M_i\defeq M\cap L_i$ for every $i\le k$.
    Then $\inner{M_1,\ldots,M_k}=M_1*\cdots*M_k\leff M$.
\end{lemma}

\begin{corollary}\label{cor_separated_in_J}
    If subgroups $H_1,\ldots,H_k\le\FF$ are freely separated, then they are freely separated in every subgroup $J\le\FF$ that contains them.
    Hence, for finitely generated subgroups $H_1,\ldots,H_k\le\FF$, we have $\sep(H_1,\ldots,H_k)=\infty$ if and only if $H_1,\ldots,H_k$ are freely separated.
\end{corollary}

\begin{proof}
    Let $\FF=J_1*\cdots*J_k$ with $H_i\le J_i$ for every $i\le k$.
    By Lemma~\ref{lemma_kurosh}, $J=(J\cap J_1)*\cdots*(J\cap J_k)*C$ for some $C\le J$, and $H_i\le J\cap J_i$ for every $i\le k$. Hence $H_1,\ldots,H_k$ are freely separated in $J$.
    The rest follows.
\end{proof}

\begin{lemma}\label{lemma_sep_pi}
    Assume that $h_1,\ldots,h_m$ is a basis of $H$.
    Then the separation rank of $\FF'$ and $H'$ in $\FF*\FF'$ is $\sep(\FF',H')=m+\pi(H)$, and $J\mapsto J\cap\FF$ is a bijection from $\CritSep(\FF',H')$ onto $\Crit(H)$.
\end{lemma}

\begin{proof}
    Let $J\le\FF*\FF'$ be a finitely generated subgroup that contains $\FF'$ and $H'$, or, equivalently, $\FF'$ and $H$.
    By Lemma~\ref{lemma_kurosh}, $J=(J\cap\FF)*\FF'*C$ for some $C\le J$. Hence $\rk J=\rk(J\cap\FF)+m+\rk C$.

    By Lemma~\ref{lemma_x_xh_sep}, applied to the free group $(J\cap\FF)*C$ in place of $\FF$, the subgroups $\FF'$ and $H'$ are freely separated in $J$ if and only if $H\leff(J\cap\FF)*C$, as $h_1,\ldots,h_m$ is a basis of $H$.
    This holds if and only if $H\leff J\cap\FF$: one implication holds by \cite[Claim 3.9(3)]{PP15}, as $H\le J\cap\FF$, and the converse holds as $J\cap\FF\leff(J\cap\FF)*C$.
    Hence, if $\FF'$ and $H'$ are not freely separated in $J$, then $\rk(J\cap\FF)\ge\pi(H)$, so $\rk J\ge m+\pi(H)$, with equality if and only if $C=1$ and $J\cap\FF\in\Crit(H)$.

    Conversely, let $K\in\Crit(H)$, and denote $J\defeq K*\FF'$.
    The homomorphism $\FF*\FF'\to\FF$ that is the identity on $\FF$ and trivial on $\FF'$ maps $J$ onto $K$, so $J\cap\FF=K$.
    As $H$ is not a free factor of $K$, the subgroups $\FF'$ and $H'$ are not freely separated in $J$, and $\rk J=m+\pi(H)$.
    Therefore $\sep(\FF',H')=m+\pi(H)$.

    If $\pi(H)=\infty$, then $\CritSep(\FF',H')=\emptyset=\Crit(H)$, by Corollary~\ref{cor_separated_in_J} for $\FF*\FF'$ in place of $\FF$.
    Otherwise, as $C=1$ for every $J\in\CritSep(\FF',H')$, the map $K\mapsto K*\FF'$ is the inverse of $J\mapsto J\cap\FF$.
\end{proof}

We now deduce Theorem~\ref{thm_PP_quantitative} from Theorem~\ref{main_quantitative_thm}. Assume that $h_1,\ldots,h_m$ is a basis of $H$, so that $\rk(H)=m$.
By Proposition~\ref{prop_x_xh_cov} for $G=S_n$, by Theorem~\ref{main_quantitative_thm} for the subgroups $\FF'$ and $H'$ of $\FF*\FF'$, and by Lemma~\ref{lemma_sep_pi}, as $n\to\infty$, for $\alpha\sim\Unif(\Hom(\FF*\FF',S_n))$,
\begin{align*}
    \E[\fix(\alpha(H))]-n^{1-m}
    &=n^{1+m}\Cov\prn*{\{\alpha(\FF').1=\{1\}\},\{\alpha(H').1=\{1\}\}}\\
    &=n^{1+m}\abs{\Crit(H)}\,n^{-m-\pi(H)}\prn*{1+O\prn*{n^{-1}}}
    =\abs{\Crit(H)}\,n^{1-\pi(H)}\prn*{1+O\prn*{n^{-1}}}.
\end{align*}

\subsubsection*{Free profinite products}\label{subsec_profinite_proofs}

We prove now the implications (\ref{claim_decomp})$\implies$(\ref{claim_profinite})$\implies$(\ref{claim_indep}) in Theorem~\ref{thm_main}.

For a free product $A*B$ of free groups, by \cite[Exercise 9.1.1(a)]{RZ10}, the profinite completion $\widehat{A*B}$ is the free profinite product of $\widehat A$ and $\widehat B$, with the natural maps.
By \cite[Corollary 9.1.4(a)]{RZ10}, these maps are injective.
Their images are the closures of $A$ and $B$, as $\widehat A$ and $\widehat B$ are compact.
Hence $\widehat{A*B}$ is the free profinite product of these closures.

By induction on $k$, if $\FF=J_1*\cdots*J_k$, then $\widehat\FF$ is the free profinite product of the closures of $J_1,\ldots,J_k$, as $\FF=J_1*(J_2*\cdots*J_k)$.
This proves the implication (\ref{claim_decomp})$\implies$(\ref{claim_profinite}).

\begin{proof}[Proof of (\ref{claim_profinite})$\implies$(\ref{claim_indep}) in Theorem~\ref{thm_main}]
    Assume that $\widehat\FF$ is the free profinite product of closed subgroups $L_1,\ldots,L_k$ with $H_i\le L_i$, and let $G$ be a finite group.
    Every homomorphism $\FF\to G$ extends to a unique continuous homomorphism $\widehat\FF\to G$, and, by the definition of a free profinite product, restricting this extension to $L_1,\ldots,L_k$ is a bijection from $\Hom(\FF,G)$ to the tuples of continuous homomorphisms $\beta_i\colon L_i\to G$.
    Hence, for $\alphaSimUHomFG$, these restrictions $\beta_1,\ldots,\beta_k$ are independent, and so are $\alpha(H_i)=\beta_i(H_i)$, as $H_i\le\FF\cap L_i$.
\end{proof}

\subsubsection*{The groups \texorpdfstring{$\SL_2(\F_p)$}{SL2(Fp)}}

The following remark was found using AI.
By this remark, the implication (\ref{claim_nonpos})$\implies$(\ref{claim_decomp}) in Theorem~\ref{thm_main} fails if, in (\ref{claim_nonpos}), the action of $S_n$ on $\{1,\ldots,n\}$ is replaced by the action of $\SL_2(\F_p)$ on $\F_p^2\setminus\{0\}$.

\begin{remark}\label{rem_SL2}
    Let $p\ge5$ be a prime, let ${\alpha\sim\Unif(\Hom(\FF,\SL_2(\F_p)))}$, and let $0\ne v\in\F_p^2$.
    Then $\Cov\prn*{\{\alpha(x^3)v=v\},\{\alpha(x^4)v=v\}}<0$.
\end{remark}

\begin{proof}
    Denote $G\defeq\SL_2(\F_p)$ and $g\defeq\alpha(x)$, which is uniformly distributed in $G$, and let $U\le G$ be the stabilizer of $v$, which has order $|G|/|\F_p^2\setminus\{0\}|=p(p^2-1)/(p^2-1)=p$.
    Since $g=g^4g^{-3}$, both $g^3$ and $g^4$ fix $v$ if and only if $g$ fixes $v$, which has probability $|U|/|G|=1/(p^2-1)$.

    By the Cayley--Hamilton theorem, $g^2=\mathrm{tr}(g)g-I$, so, if $\mathrm{tr}(g)=-1$, then $g^3=-g^2-g=I$, and, if $\mathrm{tr}(g)=0$, then $g^4=(-I)^2=I$.
    The elements of $U$ have trace $2$, and, for every $t\in\F_p$, at least $p(p-1)$ elements of $G$ have trace $t$.\footnote{For every $a\in\F_p$, the equation $bc=a(t-a)-1$ has at least $p-1$ solutions $(b,c)\in\F_p^2$, and, for each of them, the matrix $\prn*{\begin{smallmatrix}a&b\\c&t-a\end{smallmatrix}}$ is an element of $G$ with trace $t$.}
    As $p\ge5$, the traces $2$, $-2$, $-1$ and $0$ are distinct in $\F_p$.
    Hence, as $g^4v=v$ whenever $g\in-U$, we have
    \begin{align*}
        \Pr(g^3v=v)&\ge\Pr(\mathrm{tr}(g)=-1)+\Pr(g\in U)\ge\frac{p(p-1)+p}{|G|}=\frac{p}{p^2-1},\enskip\textup{and}\\
        \Pr(g^4v=v)&\ge\Pr(\mathrm{tr}(g)=0)+\Pr(g\in U)+\Pr(g\in-U)\ge\frac{p(p-1)+2p}{|G|}=\frac{1}{p-1},\enskip\textup{so}\\
        \Pr(g^3v=v)\Pr(g^4v=v)&\ge\frac{p}{(p^2-1)(p-1)}>\frac{1}{p^2-1}=\Pr(g^3v=g^4v=v).
    \end{align*}
\end{proof}

\section{Preliminaries}\label{sec_prelim}

We recall four notions for subgroups of $\FF$: the function $\Phi$, algebraic extensions, algebraic closures, and the right M\"obius inversion $\RR$.

\subsubsection*{The function \texorpdfstring{$\Phi$}{Phi}}\label{subsec_Phi}

Following \cite[(2.1)]{PP15}, for finitely generated free groups $H\le J$ and $n\in\Z_{\ge1}$, we denote
\[
    \Phi_{H\to J}(n)\defeq\E_{\alpha\sim\Unif(\Hom(J,S_n))}\brackets*{\fix(\alpha(H))}.
\]

\phantomsection\subsubsection*{Algebraic extensions}\label{subsec_alg_ext}

Following Kapovich and Myasnikov \cite[Definition 11.1]{KM02},\footnote{In \cite[Definition 11.1]{KM02}, where $K\le H$ is our $H\le J$, the equation ``$H=K*C$'' is a misprint for $H=K'*C$, for a subgroup $K'$ that contains $K$.} a subgroup $J\le\FF$ is an \textbf{algebraic extension} of a subgroup $H\le J$ if $H$ is not contained in any proper free factor of $J$.
We denote this by $H\lealg J$.

Takahasi proved in \cite[Theorem 2]{Tak51} that a finitely generated subgroup $H\le\FF$ has finitely many algebraic extensions, and by \cite[Theorem 11.2(1)]{KM02}, they are finitely generated.
For finitely generated subgroups $H\le J$ of $\FF$, denote the finite set of the algebraic extensions of $H$ that are contained in $J$ by
\[
    \Decompalg(H\to J)\defeq\braces*{N\le J\mid H\lealg N}.
\]

\begin{proposition}[\cite{MVW07}]\label{prop_MVW}
    Let $H\le M$ and $H_1\le K_1,\ldots,H_k\le K_k$ be subgroups of $\FF$.
    \begin{enumerate}
        \item \label{item_closure} By \cite[Theorem 3.16]{MVW07}, if $H$ is finitely generated, then there is a unique subgroup $L$ with $H\lealg L\leff M$. Moreover, $N\le L$ for every algebraic extension $N\le M$ of $H$.
        \item \label{item_join_alg} By \cite[Proposition 3.12]{MVW07}, if $H_i\lealg K_i$ for every $i\le k$, then $\inner{H_1,\ldots,H_k}\lealg\inner{K_1,\ldots,K_k}$.
        Conversely, if $\inner{H_1,\ldots,H_k}\lealg\inner{K_1,\ldots,K_k}=K_1*\cdots*K_k$, then $H_i\lealg K_i$ for every $i\le k$.
    \end{enumerate}
\end{proposition}

Following \cite[the paragraph after Remark 3.17]{MVW07}, for subgroups $H\le M$ of $\FF$ with $H$ finitely generated, the unique subgroup $L$ with $H\lealg L\leff M$, given by Proposition~\ref{prop_MVW}(\ref{item_closure}), is called the \textbf{algebraic closure} of $H$ in $M$, and we denote it by $\cl_M(H)$.
For example, $\cl_{\inner{x,y}}(\inner{x^2})=\inner{x}$, as $\inner{x^2}\lealg \inner{x} \leff\inner{x,y}$.

\subsubsection*{The right M\"obius inversion}\label{subsec_mobius}

Following \cite[Section 5]{PP15}, the \textbf{right M\"obius inversion} $\RR$ of $\Phi$ consists of the functions $\RR_{H\to N}$ in the following proposition.
They are determined by Proposition~\ref{prop_PP_R}(\ref{item_PP_R_sum}), by induction on $\abs{\Decompalg(H\to N)}$.

\begin{proposition}[\cite{PP15}]\label{prop_PP_R}
    There are functions $\RR_{H\to N}\colon\Z_{\ge1}\to\Q$, for finitely generated subgroups $H\lealg N$ of $\FF$, with the following properties.
    \begin{enumerate}
        \item \label{item_PP_R_sum} By \cite[(5.3)]{PP15}, for finitely generated subgroups $H\le J$ of $\FF$ and $n\in\Z_{\ge1}$, we have
        \[
            \Phi_{H\to J}(n)=\sum_{N\in\Decompalg(H\to J)}\RR_{H\to N}(n).
        \]
        \item \label{item_PP_R_asymp} By \cite[Proposition 7.2]{PP15}, for finitely generated subgroups $H\lealg N$ of $\FF$, we have $\RR_{H\to N}(n)=n^{1-\rk N}+O\prn*{n^{-\rk N}}$ as $n\to\infty$.
    \end{enumerate}
\end{proposition}

\section{Proofs of the main theorems}\label{sec_proofs}

In this section, we prove Theorem~\ref{main_quantitative_thm}, and then deduce Theorem~\ref{thm_two_words}.
As in the proof of \cite[Theorem 1.8]{PP15}, we start by decomposing $n\Cov(\{\alpha(H_i).1=\{1\}\}_{i=1}^k)$ in Equation~\eqref{eq_cov_point_expansion} below, and then we show how terms in it cancel.

Let $H_1,\ldots,H_k\le\FF$ be finitely generated subgroups, and denote $H\defeq\inner{H_1,\ldots,H_k}$.
Recall that $\sep(H_1,\ldots,H_k)$, defined in \eqref{eq_def_sep_rank}, is the least rank of a subgroup of $\FF$ that contains $H_1,\ldots,H_k$ and in which they are not freely separated, and that $\CritSep(H_1,\ldots,H_k)$ is the set of these subgroups of least rank.

For $n\in\Z_{\ge1}$ and $\alpha\sim\Unif(\Hom(\FF,S_n))$, we have $\alpha(H).1=\{1\}$ if and only if $\alpha(H_i).1=\{1\}$ for every $i\le k$.
By the formula \eqref{eq_fix_probability} for $G=S_n$, and by the definition of $\Phi_{H\to\FF}$ in Section~\ref{sec_prelim}, we have $\Pr(\alpha(H).1=\{1\})=n^{-1}\E[\fix(\alpha(H))]=n^{-1}\Phi_{H\to\FF}(n)$, and the same holds for $H_1,\ldots,H_k$.
Hence, by Definition~\ref{def_cov} and by Proposition~\ref{prop_PP_R}(\ref{item_PP_R_sum}) for $H\le\FF$ and for $H_i\le\FF$ with $i\le k$,
\begin{align}
    n\Cov(\{\alpha(H_i).1=\{1\}\}_{i=1}^k)
    &=n\Pr(\alpha(H).1=\{1\})-n\prod_{i=1}^k\Pr(\alpha(H_i).1=\{1\})\notag\\
    &=\Phi_{H\to\FF}(n)-n^{1-k}\prod_{i=1}^k\Phi_{H_i\to\FF}(n)\notag\\
    &=\sum_{N}\RR_{H\to N}(n)-\smashoperator[r]{\sum_{(M_1,\ldots,M_k)}}\,n^{1-k}\prod_{i=1}^k\RR_{H_i\to M_i}(n),\label{eq_cov_point_expansion}
\end{align}
where the first sum is over $\Decompalg(H\to\FF)$, that is, over the algebraic extensions $N$ of $H$, and the second sum is over $\prod_{i=1}^k\Decompalg(H_i\to\FF)$, that is, over the tuples $(M_1,\ldots,M_k)$ of subgroups with $H_i\lealg M_i$ for every $i\le k$.

It now remains to show how terms in Equation~\eqref{eq_cov_point_expansion} cancel, and to estimate the terms that remain.
Specifically, we compare the two sums by mapping every tuple $(M_1,\ldots,M_k)$ to the subgroup $\inner{M_1,\ldots,M_k}$ generated by $M_1,\ldots,M_k$.
We claim that if $\inner{M_1,\ldots,M_k}$ is the free product $M_1*\cdots*M_k$, then the terms of $(M_1,\ldots,M_k)$ and of $\inner{M_1,\ldots,M_k}$ cancel.
This is Proposition~\ref{prop_independent} below.

Additionally, we show that exactly $\abs{\CritSep(H_1,\ldots,H_k)}$ of the remaining terms are of size $n^{1-\sep(H_1,\ldots,H_k)}\prn*{1+O\prn*{n^{-1}}}$, and that the others are of size at most $O\prn*{n^{-\sep(H_1,\ldots,H_k)}}$.

This concludes the sketch of the proof of Theorem~\ref{main_quantitative_thm}.
We now prove the remaining claims, after which we prove Theorem~\ref{main_quantitative_thm} formally.

\begin{definition}\label{def_independent}
    We say that a tuple $(L_1,\ldots,L_k)$ of finitely generated subgroups of $\FF$ is \textbf{independent} if $\inner{L_1,\ldots,L_k}=L_1*\cdots*L_k$.
\end{definition}

We use the name ``independent'' because, if $L\defeq\inner{L_1,\ldots,L_k}=L_1*\cdots*L_k$, then, for $n\in\Z_{\ge1}$ and $\alpha\sim\Unif(\Hom(L,S_n))$, the restrictions of $\alpha$ to $L_1,\ldots,L_k$ are independent.

If $H_i\lealg M_i$ for every $i\le k$, then $H\lealg\inner{M_1,\ldots,M_k}$, by Proposition~\ref{prop_MVW}(\ref{item_join_alg}).
Hence we can define a map
\[
    \psi\colon\prod_{i=1}^k\Decompalg(H_i\to\FF)\to\Decompalg(H\to\FF),\qquad\psi(M_1,\ldots,M_k)\defeq\inner{M_1,\ldots,M_k}.
\]

\begin{lemma}\label{lemma_psi_injective}
    If $\psi(M_1,\ldots,M_k)=\psi(M_1',\ldots,M_k')$ for tuples $(M_1,\ldots,M_k)$ and $(M_1',\ldots,M_k')$ in $\prod_{i=1}^k\Decompalg(H_i\to\FF)$, and $(M_1,\ldots,M_k)$ is independent, then $M_i'=M_i$ for every $i\le k$.
\end{lemma}

\begin{proof}
    Denote $M\defeq\inner{M_1,\ldots,M_k}=M_1*\cdots*M_k$.
    For every $i\le k$, we have $H_i\lealg M_i\leff M$, that is, $M_i=\cl_M(H_i)$.
    Therefore, by the last claim of Proposition~\ref{prop_MVW}(\ref{item_closure}), $M_i'\le M_i$ for every $i\le k$, as $H_i\lealg M_i'\le M$.

    Hence, by the normal form in $M_1*\cdots*M_k$, we have $\inner{M_1',\ldots,M_k'}=M_1'*\cdots*M_k'$, and its intersection with $M_i$ is $M_i'$ for every $i\le k$.
    Thus, as $\inner{M_1',\ldots,M_k'}=M$, we have $M_i'=M\cap M_i=M_i$ for every $i\le k$.
\end{proof}

\begin{lemma}\label{lemma_indep_psi}
    Let $(L_1,\ldots,L_k)$ be an independent tuple of subgroups of $\FF$ with $H_i\le L_i$ for every $i\le k$, and denote $L\defeq\inner{L_1,\ldots,L_k}$.
    Then every tuple in $\prod_{i=1}^k\Decompalg(H_i\to L_i)$ is independent, and $\psi$ restricts to a bijection from $\prod_{i=1}^k\Decompalg(H_i\to L_i)$ onto ${\Decompalg(H\to L)}$.
\end{lemma}

\begin{proof}
    Let $(M_1,\ldots,M_k)\in\prod_{i=1}^k\Decompalg(H_i\to L_i)$.
    Then $\inner{M_1,\ldots,M_k}=M_1*\cdots*M_k\le L$, as $L=L_1*\cdots*L_k$ and $M_i\le L_i$ for every $i\le k$.
    That is, $(M_1,\ldots,M_k)$ is independent, and $\psi(M_1,\ldots,M_k)\in\Decompalg(H\to L)$.
    Hence $\psi$ is injective on $\prod_{i=1}^k\Decompalg(H_i\to L_i)$, by Lemma~\ref{lemma_psi_injective}.

    To show that $\psi$ maps this set onto $\Decompalg(H\to L)$, let $M\in\Decompalg(H\to L)$, and denote $M_i\defeq M\cap L_i$ for every $i\le k$.
    By Lemma~\ref{lemma_kurosh}, $\inner{M_1,\ldots,M_k}=M_1*\cdots*M_k\leff M$.
    This free factor contains $H$, as $H_i\le M\cap L_i=M_i$ for every $i\le k$.
    Hence $\inner{M_1,\ldots,M_k}=M$, as $H\lealg M$.
    Therefore, by the converse in Proposition~\ref{prop_MVW}(\ref{item_join_alg}), $H_i\lealg M_i$ for every $i\le k$, and $\psi(M_1,\ldots,M_k)=M$.
\end{proof}

\begin{proposition}\label{prop_independent}
    Let $(L_1,\ldots,L_k)$ be an independent tuple of subgroups of $\FF$ with $H_i\lealg L_i$ for every $i\le k$, and denote $L\defeq\inner{L_1,\ldots,L_k}$.
    Then, for every $n\in\Z_{\ge1}$, we have $\RR_{H\to L}(n)=n^{1-k}\prod_{i=1}^k\RR_{H_i\to L_i}(n)$.
\end{proposition}

\begin{proof}
    Let $n\in\Z_{\ge1}$.
    We first show that
    \begin{equation}\label{eq_Phi_product}
        \Phi_{H\to L}(n)=n^{1-k}\prod_{i=1}^k\Phi_{H_i\to L_i}(n).
    \end{equation}

    Let $\alpha\sim\Unif(\Hom(L,S_n))$.
    As $L=L_1*\cdots*L_k$, the restrictions of $\alpha$ to $L_1,\ldots,L_k$ are independent and uniformly distributed.
    We have $\alpha(H).1=\{1\}$ if and only if $\alpha(H_i).1=\{1\}$ for every $i\le k$.
    Hence, by the formula \eqref{eq_fix_probability} for $\alpha$ and for its restrictions,
    \[
        n^{-1}\Phi_{H\to L}(n)=\Pr(\alpha(H).1=\{1\})=\prod_{i=1}^k\Pr(\alpha(H_i).1=\{1\})=\prod_{i=1}^kn^{-1}\Phi_{H_i\to L_i}(n).
    \]

    We prove the formula for $\RR_{H\to L}$, for all independent tuples $(L_1,\ldots,L_k)$ with $H_i\lealg L_i$ for every $i\le k$, by induction on $\abs{\Decompalg(H\to L)}$.

    By Proposition~\ref{prop_PP_R}(\ref{item_PP_R_sum}) for $H\le L$ and the bijection in Lemma~\ref{lemma_indep_psi}, by the formula \eqref{eq_Phi_product}, and by Proposition~\ref{prop_PP_R}(\ref{item_PP_R_sum}) for $H_i\le L_i$ with $i\le k$,
    \[
        \sum_{(M_1,\ldots,M_k)}\RR_{H\to\inner{M_1,\ldots,M_k}}(n)=\Phi_{H\to L}(n)=n^{1-k}\prod_{i=1}^k\Phi_{H_i\to L_i}(n)=\sum_{(M_1,\ldots,M_k)}n^{1-k}\prod_{i=1}^k\RR_{H_i\to M_i}(n),
    \]
    where both sums are over $\prod_{i=1}^k\Decompalg(H_i\to L_i)$.

    Let $(M_1,\ldots,M_k)\ne(L_1,\ldots,L_k)$ be a tuple in these sums, and denote $M\defeq\inner{M_1,\ldots,M_k}$.
    By Lemma~\ref{lemma_indep_psi}, $(M_1,\ldots,M_k)$ is independent, and $M\ne L$, as $\psi(L_1,\ldots,L_k)=L$.
    Hence $\Decompalg(H\to M)$ is a proper subset of $\Decompalg(H\to L)$, as $M\subsetneq L$ and, by Proposition~\ref{prop_MVW}(\ref{item_join_alg}), $L\in\Decompalg(H\to L)$.

    By the induction hypothesis for $(M_1,\ldots,M_k)$, its terms in the two sums are equal: $\RR_{H\to M}(n)=n^{1-k}\prod_{i=1}^k\RR_{H_i\to M_i}(n)$.
    Finally, since the two sums are equal, and so are the terms of every tuple other than $(L_1,\ldots,L_k)$, the terms of $(L_1,\ldots,L_k)$ are equal too, i.e., $\RR_{H\to L}(n)=n^{1-k}\prod_{i=1}^k\RR_{H_i\to L_i}(n)$.
\end{proof}

\begin{lemma}\label{lemma_closure}
    Let $J\le\FF$ be a subgroup that contains $H$.
    Then $H_1,\ldots,H_k$ are freely separated in $J$ if and only if $\cl_J(H)=\inner{\cl_J(H_1),\ldots,\cl_J(H_k)}=\cl_J(H_1)*\cdots*\cl_J(H_k)$.
\end{lemma}

\begin{proof}
    If $\cl_J(H)=\cl_J(H_1)*\cdots*\cl_J(H_k)$, then $J=\cl_J(H_1)*\cdots*\cl_J(H_k)*C$ for some $C\le J$, as $\cl_J(H)\leff J$.
    Hence $H_1,\ldots,H_k$ are freely separated in $J$, as $H_i\le\cl_J(H_i)$ for every $i\le k$.

    Conversely, let $J=J_1*\cdots*J_k$ with $H_i\le J_i$ for every $i\le k$, and denote $L_i\defeq\cl_{J_i}(H_i)$ for every $i\le k$.
    We show that $L_i=\cl_J(H_i)$ for every $i\le k$, and that $\cl_J(H)=\inner{L_1,\ldots,L_k}=L_1*\cdots*L_k$.

    For every $i\le k$, we have $H_i\lealg L_i\leff J_i\leff J$, so $L_i=\cl_J(H_i)$, by the uniqueness in Proposition~\ref{prop_MVW}(\ref{item_closure}).
    As $J=J_1*\cdots*J_k$ and $L_i\leff J_i$ for every $i\le k$, we have $\inner{L_1,\ldots,L_k}=L_1*\cdots*L_k\leff J$.
    By Proposition~\ref{prop_MVW}(\ref{item_join_alg}), $H\lealg\inner{L_1,\ldots,L_k}$.
    Thus $\inner{L_1,\ldots,L_k}=\cl_J(H)$, by the uniqueness in Proposition~\ref{prop_MVW}(\ref{item_closure}).
\end{proof}

Denote by $\Dep$ the set of tuples in $\prod_{i=1}^k\Decompalg(H_i\to\FF)$ that are not independent.
Denote by $\Dep'$ the set of subgroups $N\in\Decompalg(H\to\FF)$ that are not of the form $\psi(M_1,\ldots,M_k)$ for an independent tuple $(M_1,\ldots,M_k)\in\prod_{i=1}^k\Decompalg(H_i\to\FF)$.
By Lemma~\ref{lemma_psi_injective}, $\psi$ maps $\Dep$ into $\Dep'$.

\begin{lemma}\label{lemma_dep}
    An algebraic extension $N$ of $H$ is in $\Dep'$ if and only if $H_1,\ldots,H_k$ are not freely separated in $N$.
\end{lemma}

\begin{proof}
    If $N\notin\Dep'$, then $N=\inner{M_1,\ldots,M_k}=M_1*\cdots*M_k$ for some independent $(M_1,\ldots,M_k)\in\prod_{i=1}^k\Decompalg(H_i\to\FF)$.
    Hence $H_1,\ldots,H_k$ are freely separated in $N$, as $H_i\le M_i$ for every $i\le k$.

    Conversely, assume that $H_1,\ldots,H_k$ are freely separated in $N$.
    As $H\lealg N$, we have $\cl_N(H)=N$.
    Hence, by Lemma~\ref{lemma_closure} with $J=N$, we have $N=\inner{\cl_N(H_1),\ldots,\cl_N(H_k)}=\cl_N(H_1)*\cdots*\cl_N(H_k)$.
    Thus the tuple $(\cl_N(H_1),\ldots,\cl_N(H_k))\in\prod_{i=1}^k\Decompalg(H_i\to\FF)$ is independent, and $\psi$ maps it to $N$. Therefore $N\notin\Dep'$.
\end{proof}

\begin{lemma}\label{lemma_critsep}
    We have $\CritSep(H_1,\ldots,H_k)\subseteq\Dep'$. In particular, $\CritSep(H_1,\ldots,H_k)$ is finite.
\end{lemma}

\begin{proof}
    Let $J\in\CritSep(H_1,\ldots,H_k)$.
    We show that $J=\cl_J(H)$.
    By the definition \eqref{eq_def_sep_rank} of $\sep$, the subgroups $H_1,\ldots,H_k$ are not freely separated in $J$, and $\rk J$ is the least rank of a subgroup of $\FF$ that contains $H_1,\ldots,H_k$ and in which they are not freely separated.

    Denote $L\defeq\cl_J(H)$, so that $J=L*C$ for some $C\le J$.
    If $H_1,\ldots,H_k$ are freely separated in $L$, that is, $L=L_1*\cdots*L_k$ with $H_i\le L_i$ for every $i\le k$, then they are freely separated in $J=L_1*\cdots*L_k*C$.
    Hence $H_1,\ldots,H_k$ are not freely separated in $L$.
    Therefore $\rk J\le\rk L$, by the minimality of $\rk J$, as $L$ contains $H_1,\ldots,H_k$.
    By \cite[Theorem 11.2(1)]{KM02}, the algebraic extension $L$ of $H$ is finitely generated.
    Hence, as $\rk L+\rk C=\rk J\le\rk L$, the subgroup $C$ is trivial, and $J=L$.

    In particular, $H\lealg J$, so $J\in\Dep'$, by Lemma~\ref{lemma_dep}.
    The last claim follows, as $\Dep'\subseteq\Decompalg(H\to\FF)$ is finite.
\end{proof}

\begin{proof}[Proof of Theorem~\ref{main_quantitative_thm}]
    Recall Equation~\eqref{eq_cov_point_expansion}. We cancel the terms of the independent tuples in it, and estimate the remaining terms by Proposition~\ref{prop_PP_R}(\ref{item_PP_R_asymp}).
    Let $n\in\Z_{\ge1}$ and $\alpha\sim\Unif(\Hom(\FF,S_n))$.

    By Lemma~\ref{lemma_psi_injective}, $\psi$ is injective on the independent tuples in $\prod_{i=1}^k\Decompalg(H_i\to\FF)$, and by the definition of $\Dep'$, it maps them onto $\Decompalg(H\to\FF)\setminus\Dep'$.
    By Proposition~\ref{prop_independent}, for every independent tuple $(M_1,\ldots,M_k)$, the terms of $(M_1,\ldots,M_k)$ and of $\psi(M_1,\ldots,M_k)$ in Equation~\eqref{eq_cov_point_expansion} cancel.
    Therefore
    \begin{equation}\label{eq_cov_point_dep}
        n\Cov(\{\alpha(H_i).1=\{1\}\}_{i=1}^k)
        =\sum_{N\in\Dep'}\RR_{H\to N}(n)-\sum_{(M_1,\ldots,M_k)\in\Dep}n^{1-k}\prod_{i=1}^k\RR_{H_i\to M_i}(n).
    \end{equation}

    Let $(M_1,\ldots,M_k)\in\Dep$, and denote $N\defeq\psi(M_1,\ldots,M_k)\in\Dep'$.
    We show that the term of $(M_1,\ldots,M_k)$ is $O\prn*{n^{-\rk N}}$.

    Let $\varphi$ be the homomorphism from the external free product of the groups $M_1,\ldots,M_k$ to $N$ whose restriction to $M_i$ is the inclusion $M_i\le N$ for every $i\le k$.
    It is surjective, as $N=\inner{M_1,\ldots,M_k}$, and it is not injective, as $(M_1,\ldots,M_k)$ is not independent.
    The external free product of the groups $M_1,\ldots,M_k$ is a free group of rank $\rk M_1+\cdots+\rk M_k$.
    Hence $\rk N<\rk M_1+\cdots+\rk M_k$, as $N$ is generated by $\rk M_1+\cdots+\rk M_k$ elements, and free groups of finite rank are Hopfian.
    Therefore, by Proposition~\ref{prop_PP_R}(\ref{item_PP_R_asymp}),
    \[
        n^{1-k}\prod_{i=1}^k\RR_{H_i\to M_i}(n)=n^{1-k}\prod_{i=1}^kO\prn*{n^{1-\rk M_i}}=O\prn*{n^{1-\rk M_1-\cdots-\rk M_k}}\subseteq O\prn*{n^{-\rk N}}.
    \]

    For every $N\in\Dep'$, we have $\RR_{H\to N}(n)=n^{1-\rk N}\prn*{1+O\prn*{n^{-1}}}$, by Proposition~\ref{prop_PP_R}(\ref{item_PP_R_asymp}).
    Hence, by Equation~\eqref{eq_cov_point_dep}, and as $\Dep$ and $\Dep'$ are finite and the terms $n^{1-\rk N}$ are positive,
    \[
        n\Cov(\{\alpha(H_i).1=\{1\}\}_{i=1}^k)=\prn*{1+O\prn*{n^{-1}}}\sum_{N\in\Dep'}n^{1-\rk N}.
    \]

    It remains to estimate $\sum_{N\in\Dep'}n^{1-\rk N}$.
    By Lemma~\ref{lemma_dep}, $\Dep'$ is the set of algebraic extensions $N$ of $H$ such that $H_1,\ldots,H_k$ are not freely separated in $N$.
    If $\sep(H_1,\ldots,H_k)=\infty$, then $\Dep'=\emptyset$, by the definition \eqref{eq_def_sep_rank} of $\sep$, as every algebraic extension of $H$ is finitely generated.
    Hence both sides of the formula in Theorem~\ref{main_quantitative_thm} vanish.

    Otherwise, $\CritSep(H_1,\ldots,H_k)$ is non-empty, and, by Lemma~\ref{lemma_critsep}, it is precisely the set of elements of $\Dep'$ of minimal rank, which is $\sep(H_1,\ldots,H_k)$.
    Hence, as $\Dep'$ is finite,
    \[
        \sum_{N\in\Dep'}n^{1-\rk N}=\abs*{\CritSep(H_1,\ldots,H_k)}\,n^{1-\sep(H_1,\ldots,H_k)}\prn*{1+O\prn*{n^{-1}}}.
    \]
    Therefore the covariance in Theorem~\ref{main_quantitative_thm} equals
    \[
        \abs*{\CritSep(H_1,\ldots,H_k)}\,n^{-\sep(H_1,\ldots,H_k)}\prn*{1+O\prn*{n^{-1}}},
    \]
    which is the formula in Theorem~\ref{main_quantitative_thm}.

    By Corollary~\ref{cor_separated_in_J}, $\sep(H_1,\ldots,H_k)=\infty$ if and only if $H_1,\ldots,H_k$ are freely separated.
    Hence, unless $H_1,\ldots,H_k$ are freely separated, the covariance is positive for every large enough $n$, as $\CritSep(H_1,\ldots,H_k)\ne\emptyset$.
\end{proof}

\begin{example}\label{example_independent}
    Let $k=2$, let $\FF=\inner{x,y,z}$, and let $H_1\defeq\inner{x}$ and $H_2\defeq\inner{yxy^{-1}}$, so that $H=\inner{x,yxy^{-1}}=H_1*H_2$.
    By \cite[Claim 3.9(3)]{PP15}, for $i\in\{1,2\}$, the free factor $H_i$ of $\FF$ is a free factor of every subgroup that contains $H_i$, so $H_i$ is the only algebraic extension of $H_i$.

    The only algebraic extensions of $H$ are $H$ and $\inner{x,y}$. The subgroup $\inner{x,y}$ is an algebraic extension of $H$, as its proper free factors are cyclic and $H$ is not cyclic. We now show that there are no other algebraic extensions.
    By \cite[Proposition 3.7(i) and the paragraph after Lemma 2.4]{MVW07}, for every algebraic extension $K$ of $H$, the morphism between the reduced graphs of $H$ and of $K$ with respect to $\{x,y,z\}$, defined in \cite[Section 2.1 and Lemma 2.3]{MVW07}, is surjective.
    The reduced graph of $H$ has two vertices: the base vertex, with a loop labelled $x$, and the end of the edge labelled $y$ from the base vertex, with a loop labelled $x$.
    Hence the reduced graph of $K$ is either this graph, and then $K=H$, or the graph with one vertex and loops labelled $x$ and $y$, and then $K=\inner{x,y}$.

    Hence the expansion \eqref{eq_cov_point_expansion} is $\RR_{H\to H}(n)+\RR_{H\to\inner{x,y}}(n)-n^{-1}\RR_{H_1\to H_1}(n)\RR_{H_2\to H_2}(n)$, and $\RR_{H\to H}(n)=n^{-1}\RR_{H_1\to H_1}(n)\RR_{H_2\to H_2}(n)$, by Proposition~\ref{prop_independent} for the independent tuple $(H_1,H_2)$.
    Thus the covariance equals $n^{-1}\RR_{H\to\inner{x,y}}(n)$.

    As the independent tuple $(H_1,H_2)$ is the only tuple in $\prod_{i=1}^2\Decompalg(H_i\to\FF)$, and $\psi(H_1,H_2)=H$, we have $\Dep=\emptyset$ and $\Dep'=\{\inner{x,y}\}$.
    By Lemma~\ref{lemma_dep}, the subgroups $H_1$ and $H_2$ are not freely separated in $\inner{x,y}$. Hence $\sep(H_1,H_2)\le2$, and $\CritSep(H_1,H_2)\ne\emptyset$.
    Therefore, by Lemma~\ref{lemma_critsep}, $\CritSep(H_1,H_2)=\{\inner{x,y}\}$, as in Table~\ref{table_examples}, and $\sep(H_1,H_2)=2$.
\end{example}

\begin{proof}[Proof of Theorem~\ref{thm_two_words}]
    For $n\in\Z_{\ge1}$ and $i\in\{1,2\}$, we have $\alpha(w_i).1=1$ if and only if $\alpha(\inner{w_i}).1=\{1\}$.
    Hence the difference between the two sides of the inequality in Theorem~\ref{thm_two_words} is $\Cov(\{\alpha(\inner{w_i}).1=\{1\}\}_{i=1}^2)$.
    By Theorem~\ref{main_quantitative_thm} for $\inner{w_1}$ and $\inner{w_2}$, and by Corollary~\ref{cor_separated_in_J}, this covariance vanishes if $w_1$ and $w_2$ are freely separated, and otherwise it is positive for every large enough $n$.
\end{proof}

\appendix

\section{The category of multisets of conjugacy classes}\label{app_multisets}

Hanany and Puder \cite{HP23} generalized an inclusion $H\le J$ of subgroups to a morphism between multisets of conjugacy classes of subgroups, and generalized the notions of Section~\ref{sec_prelim} accordingly.
We now present these generalizations. We use them only in the next appendices.

For a subgroup $H\le\FF$, denote its conjugacy class by $H^{\FF}$.
Following \cite[Section 2]{HP23}, we denote by $\MOCC$ the category of finite \underline{m}ultisets \underline{o}f \underline{c}onjugacy \underline{c}lasses of non-trivial finitely generated subgroups of $\FF$, with the morphisms in Definition~\ref{def_morphism}.
We denote an object $\Gamma$ of $\MOCC$ by $\{H_1^{\FF},\ldots,H_\ell^{\FF}\}$, for $\ell\in\Z_{\ge0}$ and fixed representatives $H_1,\ldots,H_\ell$, and denote $|\Gamma|\defeq\ell$.

\begin{definition}[{\cite[Definition 2.1]{HP23}}]\label{def_morphism}
    Let $\Gamma=\{H_1^{\FF},\ldots,H_\ell^{\FF}\}$ and $\Delta=\{J_1^{\FF},\ldots,J_m^{\FF}\}$ be objects of $\MOCC$.
    A \textbf{morphism} $\eta\colon\Gamma\to\Delta$ is a pair $\eta=(\bar\eta,(J_{\bar\eta(i)}u_i)_{i=1}^\ell)$ of a map $\bar\eta\colon\{1,\ldots,\ell\}\to\{1,\ldots,m\}$ and cosets $J_{\bar\eta(i)}u_i\in J_{\bar\eta(i)}\backslash\FF$ with $u_iH_iu_i^{-1}\le J_{\bar\eta(i)}$, for $i\le\ell$.

    For a morphism $\theta=(\bar\theta,(K_{\bar\theta(a)}w_a)_{a=1}^m)$ from $\Delta$ to $\{K_1^{\FF},\ldots,K_r^{\FF}\}$, the composition is
    \[
        \theta\circ\eta\defeq\prn*{\bar\theta\circ\bar\eta,\,\prn*{K_{\bar\theta(\bar\eta(i))}w_{\bar\eta(i)}u_i}_{i=1}^\ell},
    \]
    which does not depend on the representatives $u_i$ and $w_a$ of the cosets.
\end{definition}

For example, there is a morphism $\eta$ from $\{\inner{x^2}^{\FF},\inner{x^3}^{\FF},\inner{xyx^{-1}}^{\FF}\}$ to $\{\inner{x}^{\FF},\inner{y}^{\FF}\}$ with $\bar\eta(1)=\bar\eta(2)=1$, $\bar\eta(3)=2$ and the cosets $\inner{x}$, $\inner{x}$ and $\inner{y}x^{-1}$, as $x^2,x^3\in\inner{x}$ and $x^{-1}(xyx^{-1})x=y$.

If $\Delta=\{J^{\FF}\}$ has one element, then $\bar\eta$ is constant, and we say that $\eta$ is \textbf{given by} the cosets $Ju_1,\ldots,Ju_\ell$.
In particular, every object of $\MOCC$ has a unique morphism to $\{\FF^{\FF}\}$, as $\FF\backslash\FF$ has one element.

For non-trivial finitely generated subgroups $H\le J$ of $\FF$, denote by $\iota_{H,J}\colon\{H^{\FF}\}\to\{J^{\FF}\}$ the morphism given by the coset $J$.
Then $\iota_{J,L}\circ\iota_{H,J}=\iota_{H,L}$ for $H\le J\le L\le\FF$.

\begin{observation}\label{obs_iso}
    A morphism $\eta=(\bar\eta,(J_{\bar\eta(i)}u_i)_{i=1}^\ell)$ from $\Gamma=\{H_1^{\FF},\ldots,H_\ell^{\FF}\}$ to $\Delta=\{J_1^{\FF},\ldots,J_m^{\FF}\}$ is an isomorphism if and only if $\bar\eta$ is bijective and $u_iH_iu_i^{-1}=J_{\bar\eta(i)}$ for every~$i\le\ell$.
\end{observation}

For example, other representatives of the classes in $\Gamma$ give an isomorphic object.

We note that most of the results of \cite{HP23} are phrased in terms of multi core graphs.
However, by \cite[(3.1) and the paragraph after Definition 3.2]{HP23}, the category $\MOCC$ is equivalent to the category of multi core graphs, defined in \cite[Definitions 3.1 and 3.2]{HP23}.
Hence the results of Hanany and Puder on multi core graphs hold in $\MOCC$.

Following \cite[(2.4) and Definition 3.4]{HP23}, for a morphism $\eta=(\bar\eta,(J_{\bar\eta(i)}u_i)_{i=1}^\ell)$ from $\{H_1^{\FF},\ldots,H_\ell^{\FF}\}$ to $\{J_1^{\FF},\ldots,J_m^{\FF}\}$ and for $n\in\Z_{\ge1}$, denote
\begin{equation}\label{eq_def_Phi_eta}
    \Phi_\eta(n)\defeq\E\brackets*{\prod_{i=1}^{\ell}\fix\prn*{\varphi_{\bar\eta(i)}\prn*{u_iH_iu_i^{-1}}}},
\end{equation}
where $\varphi_a\in\Hom(J_a,S_n)$, for $a\le m$, are independent and uniformly random.
The expectation $\Phi_\eta(n)$ does not depend on the representatives $u_i$, as $\fix(\varphi_a(jKj^{-1}))=\fix(\varphi_a(K))$ for $j\in J_a$ and $K\le J_a$.
This is indeed a generalization of the definition of $\Phi$ in Section~\ref{sec_prelim}, as $\Phi_{\iota_{H,J}}=\Phi_{H\to J}$.

\subsubsection*{Free and algebraic morphisms}\label{subsec_free_alg}

Hanany and Puder generalized free factors to free morphisms, and algebraic extensions to algebraic morphisms.

\begin{definition}[{\cite[Definitions 4.2 and 4.6]{HP23}}]\label{def_free_alg}
    Let $\eta=(\bar\eta,(J_{\bar\eta(i)}u_i)_{i=1}^\ell)$ be a morphism from $\{H_1^{\FF},\ldots,H_\ell^{\FF}\}$ to $\{J_1^{\FF},\ldots,J_m^{\FF}\}$.

    The morphism $\eta$ is \textbf{free} if the representatives $u_i$ of the cosets $J_{\bar\eta(i)}u_i$ can be chosen so that, for every $a\le m$, the subgroup of $J_a$ generated by the subgroups $u_iH_iu_i^{-1}$ with $\bar\eta(i)=a$ is their free product, and it is a free factor of $J_a$:
    \[
        \mathop{\scalebox{1.5}{\raisebox{-0.2ex}{$\ast$}}}_{i\in\bar\eta^{-1}(a)}u_iH_iu_i^{-1}\leff J_a.
    \]

    The morphism $\eta$ is \textbf{algebraic} if in every decomposition $\eta=\eta_2\circ\eta_1$ with $\eta_2$ free, the morphism $\eta_2$ is an isomorphism.
\end{definition}

\begin{observation}\label{obs_iota}
    Let $H\le J$ be non-trivial finitely generated subgroups of $\FF$.
    By \cite[the paragraph after Definition 4.1]{HP23}, the morphism $\iota_{H,J}$ is free if and only if $H\leff J$, and it is algebraic if and only if $H\lealg J$.
\end{observation}

\begin{proposition}[\cite{HP23}]\label{prop_free_alg}
    Let $\eta\colon\Gamma\to\Delta$ be a morphism in $\MOCC$.
    \begin{enumerate}
        \item \label{item_Phi_free} By \cite[Proposition 4.3(4)]{HP23}, if $\eta=\eta_2\circ\eta_1$ with $\eta_2$ free, then $\Phi_\eta=\Phi_{\eta_1}$.
        \item \label{item_comp_free} By \cite[Proposition 4.3(2)]{HP23}, every composition of free morphisms is free, and by \cite[Theorem 4.7(2)]{HP23}, every identity morphism is algebraic.
        \item \label{item_alg_surjective} By \cite[Theorem 4.7(1)]{HP23}, if $\eta$ is algebraic, then the map $\bar\eta$ is surjective.
        Hence, by Definition~\ref{def_morphism}, for morphisms $\theta$ and $\theta'$ from $\Delta$ with $\theta\circ\eta=\theta'\circ\eta$, we have $\theta=\theta'$.
        \item \label{item_alg_free_decomposition} By \cite[Theorem 4.9]{HP23}, there is a decomposition $\eta=\eta_2\circ\eta_1$ with $\eta_1\colon\Gamma\to\Sigma$ algebraic and $\eta_2$ free.
        It is unique up to an isomorphism: if $\eta=\eta_2'\circ\eta_1'$ with $\eta_1'\colon\Gamma\to\Sigma'$ algebraic and $\eta_2'$ free, then $\eta_1=\theta\circ\eta_1'$ and $\eta_2'=\eta_2\circ\theta$ for an isomorphism $\theta\colon\Sigma'\to\Sigma$.
        \item \label{item_alg_universal} By \cite[Theorem 4.9]{HP23}, in the notation of (\ref{item_alg_free_decomposition}), if $\eta=\eta_2'\circ\eta_1'$ with $\eta_1'\colon\Gamma\to\Sigma'$ algebraic, then $\eta_1=\theta\circ\eta_1'$ for a morphism $\theta\colon\Sigma'\to\Sigma$.
    \end{enumerate}
\end{proposition}

Following \cite[Section 4.3]{HP23}, the decomposition $\eta=\eta_2\circ\eta_1$ in Proposition~\ref{prop_free_alg}(\ref{item_alg_free_decomposition}), with $\eta_1\colon\Gamma\to\Sigma$ algebraic and $\eta_2\colon\Sigma\to\Delta$ free, is called the \textbf{algebraic--free decomposition} of $\eta$.
It generalizes the algebraic closure $H\lealg\cl_J(H)\leff J$ of subgroups, so we call $\Sigma$, which is unique by Observation~\ref{obs_iso}, the \textbf{algebraic closure} of $\Gamma$ along $\eta$, and we denote it by $\cl_\eta(\Gamma)$.
For example, for non-trivial finitely generated subgroups $H\le J$ of $\FF$, we have $\cl_{\iota_{H,J}}(\{H^{\FF}\})=\{\cl_J(H)^{\FF}\}$, by Observation~\ref{obs_iota}, as $\iota_{H,J}=\iota_{\cl_J(H),J}\circ\iota_{H,\cl_J(H)}$.
If $\eta\colon\Gamma\to\Delta$ is algebraic, then $\cl_\eta(\Gamma)=\Delta$.

Let $\eta=(\bar\eta,(J_{\bar\eta(i)}u_i)_{i=1}^\ell)$ be a morphism from $\{H_1^{\FF},\ldots,H_\ell^{\FF}\}$ to $\{J_1^{\FF},\ldots,J_m^{\FF}\}$.
For $a\le m$, denote by $\eta^{(a)}$ the morphism from $\{H_i^{\FF}\mid\bar\eta(i)=a\}$ to $\{J_a^{\FF}\}$ given by the cosets $J_au_i$ for which $\bar\eta(i)=a$.

\begin{observation}\label{obs_componentwise}
    By \cite[Definition 4.2]{HP23}, $\eta$ is free if and only if $\eta^{(a)}$ is free for every $a\le m$.
    By \cite[the paragraph after Definition 2.4]{puder2025stableII}, $\eta$ is algebraic if and only if $\eta^{(a)}$ is algebraic for every $a\le m$, as a decomposition of $\eta$ consists of decompositions of the $\eta^{(a)}$.
\end{observation}

\subsubsection*{The right M\"obius inversion for morphisms}\label{subsec_R_alg}

For a morphism $\eta\colon\Gamma\to\Delta$, denote
\[
    \Decompalg(\eta)\defeq\braces*{(\eta_1,\eta_2)\;\middle|\;\eta=\eta_2\circ\eta_1\textup{ and }\eta_1\textup{ is algebraic}}/\sim,
\]
where $(\eta_1,\eta_2)\sim(\theta\circ\eta_1,\eta_2\circ\theta^{-1})$ for every isomorphism $\theta$ from the codomain of $\eta_1$.
We denote the elements of $\Decompalg(\eta)$ by pairs $(\eta_1,\eta_2)$ that represent them.\footnote{In \cite[Definition 6.13]{HP23}, $\eta$ and $\eta_2$ are algebraic too. If $\eta$ is algebraic, then so is $\eta_2$: if $\eta_2=\theta_2\circ\theta_1$ with $\theta_2$ free, then $\eta=\theta_2\circ(\theta_1\circ\eta_1)$, so $\theta_2$ is an isomorphism.}

By \cite[around~(1.5)]{HP23}, the set $\Decompalg(\eta)$ is finite.
By Proposition~\ref{prop_free_alg}(\ref{item_alg_surjective}), in every element $(\eta_1,\eta_2)$ of $\Decompalg(\eta)$, the morphism $\eta_2$ is determined by $\eta_1$.
The set $\Decompalg(\eta)$ generalizes $\Decompalg(H\to J)$:

\begin{observation}\label{obs_decomp_iota}
    For non-trivial finitely generated subgroups $H\le J$ of $\FF$, the map ${N\mapsto(\iota_{H,N},\iota_{N,J})}$ is a bijection from $\Decompalg(H\to J)$ onto $\Decompalg(\iota_{H,J})$.
\end{observation}

\begin{proof}
    By Observation~\ref{obs_iota}, the map is well defined.
    It is injective: if $\iota_{H,N'}=\theta\circ\iota_{H,N}$ for some $N$ and $N'$ in $\Decompalg(H\to J)$ and an isomorphism $\theta$, then $\theta$ is given by the coset $N'$, so $N=N'$, by Observation~\ref{obs_iso}.

    To show that it is surjective, let $(\eta_1,\eta_2)\in\Decompalg(\iota_{H,J})$.
    By Proposition~\ref{prop_free_alg}(\ref{item_alg_surjective}), the codomain of $\eta_1$ is $\{M^{\FF}\}$ for a subgroup $M$.
    Let $Mv$ be the coset of $\eta_1$, and denote ${N\defeq v^{-1}Mv}$, which contains $H$.
    By Observation~\ref{obs_iso}, the morphism $\theta\colon\{M^{\FF}\}\to\{N^{\FF}\}$ given by the coset $Nv^{-1}$ is an isomorphism.
    Then $\theta\circ\eta_1=\iota_{H,N}$, so $H\lealg N$, by Observation~\ref{obs_iota}.
    As $(\eta_2\circ\theta^{-1})\circ\iota_{H,N}=\iota_{H,J}$, the morphism $\eta_2\circ\theta^{-1}$ is given by the coset $J$, that is, $N\le J$ and $\eta_2\circ\theta^{-1}=\iota_{N,J}$.
\end{proof}

\begin{definition}[{\cite[Definition 6.13, by analogy with (6.3)]{HP23}}]\label{def_R_alg}
    The \textbf{right M\"obius inversion} $\RR$ of $\Phi$ consists of the functions $\RR_\eta\colon\Z_{\ge1}\to\Q$, for algebraic morphisms $\eta$ in $\MOCC$, defined by the equations
    \begin{equation}\label{eq_def_R_alg}
        \Phi_\eta(n)=\sum_{(\eta_1,\eta_2)\in\Decompalg(\eta)}\RR_{\eta_1}(n)
        \qquad\textup{for every }n\in\Z_{\ge1}\!.
    \end{equation}
\end{definition}

As Hanany and Puder noted for the analogous equations in \cite[the paragraph after Definition 6.6]{HP23}, the equations \eqref{eq_def_R_alg} uniquely determine $\RR$, by induction on $\abs{\Decompalg(\eta)}$.
Moreover, by the same induction, $\RR_{\theta\circ\eta}=\RR_\eta$ for every isomorphism $\theta$, as $\Phi_{\theta\circ\eta}=\Phi_\eta$, by Proposition~\ref{prop_free_alg}(\ref{item_Phi_free}).
By Observation~\ref{obs_decomp_iota}, and as $\Phi_{\iota_{H,J}}=\Phi_{H\to J}$, we have $\RR_{\iota_{H,N}}=\RR_{H\to N}$ for non-trivial finitely generated subgroups $H\lealg N$ of $\FF$.\footnote{Hanany and Puder denoted $\RR$ by $\RR^{\alg}$, and denoted by $\RR^B$ a right M\"obius inversion that is defined with a basis $B$ of $\FF$. By \cite[Proposition 6.14]{HP23}, the two are equal on algebraic morphisms.}

The following lemma was proved for subgroups in \cite[(5.3)]{PP15}, and for surjective morphisms of multi core graphs in the proof of \cite[\mbox{Proposition 6.14}]{HP23}.

\begin{lemma}\label{lemma_R_all}
    The equation \eqref{eq_def_R_alg} holds for every morphism $\eta$ in $\MOCC$.
\end{lemma}

\begin{proof}
    Let $\eta=\theta_2\circ\theta_1$ be the algebraic--free decomposition of $\eta$.
    By Proposition~\ref{prop_free_alg}(\ref{item_Phi_free}), and by the equation \eqref{eq_def_R_alg} for the algebraic morphism $\theta_1$,
    \[
        \Phi_\eta(n)=\Phi_{\theta_1}(n)=\sum_{(\eta_1,\zeta)\in\Decompalg(\theta_1)}\RR_{\eta_1}(n)
        \qquad\textup{for every }n\in\Z_{\ge1}\!.
    \]
    Hence it suffices to show that the map $(\eta_1,\zeta)\mapsto(\eta_1,\theta_2\circ\zeta)$ is a bijection from $\Decompalg(\theta_1)$ onto $\Decompalg(\eta)$.
    It is injective, as $\zeta$ is determined by $\eta_1$.

    To show that it is surjective, let $(\eta_1,\eta_2)\in\Decompalg(\eta)$.
    By Proposition~\ref{prop_free_alg}(\ref{item_alg_universal}), $\theta_1=\zeta\circ\eta_1$ for a morphism $\zeta$, so $(\eta_1,\zeta)\in\Decompalg(\theta_1)$.
    As $(\theta_2\circ\zeta)\circ\eta_1=\eta=\eta_2\circ\eta_1$, we have $\theta_2\circ\zeta=\eta_2$, by Proposition~\ref{prop_free_alg}(\ref{item_alg_surjective}).
\end{proof}

For an object $\Delta=\{J_1^{\FF},\ldots,J_m^{\FF}\}$ of $\MOCC$, denote $\chi(\Delta)\defeq\sum_{a=1}^m(1-\rk J_a)$, which is, by \cite[Definition 3.3]{HP23}, the Euler characteristic of the corresponding multi core graph.
The following proposition, which follows from results in \cite{HP23}, extends \cite[Proposition 7.2]{PP15} from subgroups to multisets.

\begin{proposition}\label{prop_R_asymptotics}
    Let $\eta\colon\Gamma\to\Delta$ be an algebraic morphism.
    Then $\RR_\eta(n)=n^{\chi(\Delta)}+O\prn*{n^{\chi(\Delta)-1}}$ as $n\to\infty$.
\end{proposition}

\begin{proof}
    By \cite[Proposition 6.15 and its proof]{HP23}, $\RR_\eta(n)=\sum_{(\eta_1,\eta_2)\in\Decompalg(\eta)}C_{\eta_2}(n)$ for functions $C_{\eta_2}\colon\Z_{\ge1}\to\Q$ which, by \cite[Corollary 6.16]{HP23}, satisfy $C_{\eta_2}(n)=n^{\chi(\Delta)}$ if $\eta_2$ is an isomorphism, and $C_{\eta_2}(n)=O(n^{\chi(\Delta)-1})$ otherwise.
    The claim follows, as $\Decompalg(\eta)$ is finite, and $(\eta,\mathrm{id})$ is its only element for which $\eta_2$ is an isomorphism.
\end{proof}

\section{Conjugacy classes}\label{app_conj}

In this appendix, we prove Theorem~\ref{thm_conj_quantitative} and Propositions~\ref{prop_sep_conj_two} and~\ref{prop_sep_conj_words}.
The proof of Theorem~\ref{main_quantitative_thm} in Section~\ref{sec_proofs} is inspired by the proof of Theorem~\ref{thm_conj_quantitative}, but is more involved.
However, this appendix requires the machinery of Hanany and Puder \cite{HP23}, which we recalled in Appendix~\ref{app_multisets}, whereas Section~\ref{sec_proofs} requires only the notions of Section~\ref{sec_prelim}.

Let $H_1,\ldots,H_k\le\FF$ be non-trivial finitely generated subgroups, and denote $\Gamma\defeq\{H_1^{\FF},\ldots,H_k^{\FF}\}$ and $\Omega\defeq\{\FF^{\FF}\}$.
Denote by $\eta$ the unique morphism from $\Gamma$ to $\Omega$.

For every algebraic morphism $\eta_1\colon\Gamma\to\Sigma$, there is a unique morphism $\eta_2\colon\Sigma\to\Omega$, and $\eta_2\circ\eta_1=\eta$.
Hence the elements $(\eta_1,\eta_2)$ of $\Decompalg(\eta)$ correspond to the algebraic morphisms $\eta_1$ from $\Gamma$, up to isomorphisms of their codomains.
By Proposition~\ref{prop_free_alg}(\ref{item_alg_surjective}), $|\Sigma|\le k$ for every algebraic morphism $\eta_1\colon\Gamma\to\Sigma$.

\begin{proposition}\label{prop_cov_conj}
    For every $n\in\Z_{\ge1}$ and $\alphaSimUHomFSn$,
    \[
        \Cov(\fix(\alpha(H_1)),\ldots,\fix(\alpha(H_k)))=\sum_{\substack{(\eta_1,\eta_2)\in\Decompalg(\eta)\\\eta_1\colon\Gamma\to\Sigma,\ |\Sigma|<k}}\RR_{\eta_1}(n).
    \]
\end{proposition}

\begin{proof}
    Let $\Omega^k$ be the multiset with $k$ copies of $\FF^{\FF}$, and let $\eta'\colon\Gamma\to\Omega^k$ be the unique morphism with $\bar\eta'(i)=i$ for every $i\le k$.
    Denote by $\omega$ the unique morphism from $\Omega^k$ to $\Omega$, so that $\eta=\omega\circ\eta'$:
    \[
    \begin{tikzcd}
        \Gamma\arrow[r,"\eta'"]&\Omega^k\arrow[r,"\omega"]&\Omega\rlap{.}
    \end{tikzcd}
    \]

    By the definition \eqref{eq_def_Phi_eta} of $\Phi_\eta$, with $\varphi_1=\alpha$, we have $\Phi_\eta(n)=\E[\prod_{i=1}^k\fix(\alpha(H_i))]$.
    By the definition \eqref{eq_def_Phi_eta} of $\Phi_{\eta'}$, with independent copies $\varphi_1,\ldots,\varphi_k$ of $\alpha$, we have $\Phi_{\eta'}(n)=\prod_{i=1}^k\E[\fix(\alpha(H_i))]$.
    Hence, by Definition~\ref{def_cov}, and by Lemma~\ref{lemma_R_all} for $\eta$ and $\eta'$,
    \begin{align*}
        \Cov(\fix(\alpha(H_1)),\ldots,\fix(\alpha(H_k)))
        &= \E\brackets*{\prod_{i=1}^k \fix(\alpha(H_i))}-\prod_{i=1}^k \E\brackets*{\fix(\alpha(H_i))} \\
        &=\Phi_\eta(n)-\Phi_{\eta'}(n)\\
        &=\sum_{(\eta_1,\eta_2)\in\Decompalg(\eta)}\RR_{\eta_1}(n)-\sum_{(\eta_1,\eta_2)\in\Decompalg(\eta')}\RR_{\eta_1}(n).
    \end{align*}

    Define a map $\psi^{\conj}\colon\Decompalg(\eta')\to\Decompalg(\eta)$ by $\psi^{\conj}(\eta_1,\eta_2)\defeq(\eta_1,\omega\circ\eta_2)$.
    This map is analogous to the map $\psi$ in Section~\ref{sec_proofs}.

    \begin{claim}\label{claim_psi_conj}
        The map $\psi^{\conj}$ is a bijection from $\Decompalg(\eta')$ onto the set of $(\eta_1,\eta_2)\in\Decompalg(\eta)$ with $\eta_1\colon\Gamma\to\Sigma$ and $|\Sigma|=k$.
    \end{claim}

    We first explain why the claim suffices.
    The map $\psi^{\conj}$ does not change $\eta_1$, so $(\eta_1,\eta_2)$ and $\psi^{\conj}(\eta_1,\eta_2)$ have the same term $\RR_{\eta_1}(n)$ in the two sums.
    Hence, by the claim, the second sum equals the sum of the terms in the first sum for which the codomain $\Sigma$ of $\eta_1$ has $k$ elements.
    As $|\Sigma|\le k$ for every term in the first sum, the terms with $|\Sigma|<k$ remain.

    We now prove the claim.
    The map $\psi^{\conj}$ is injective, as every element $(\eta_1,\eta_2)$ of $\Decompalg(\eta')$ is determined by $\eta_1$.
    Moreover, for every such $\eta_1\colon\Gamma\to\Sigma$, the map $\bar\eta_1$ is injective, as $\bar\eta_2\circ\bar\eta_1=\bar\eta'=\mathrm{id}$, and it is surjective, by Proposition~\ref{prop_free_alg}(\ref{item_alg_surjective}), so $|\Sigma|=k$.

    Conversely, let $(\eta_1,\eta_2)\in\Decompalg(\eta)$ with $\eta_1\colon\Gamma\to\Sigma$ and $|\Sigma|=k$.
    Then $\bar\eta_1$ is bijective, by Proposition~\ref{prop_free_alg}(\ref{item_alg_surjective}).
    Let $\eta_2'\colon\Sigma\to\Omega^k$ be the morphism with $\bar\eta_2'=\bar\eta_1^{-1}$.
    As $\FF\backslash\FF$ has one element, every morphism $\theta$ to $\Omega^k$ or to $\Omega$ is determined by $\bar\theta$.
    Hence $\eta_2'\circ\eta_1=\eta'$ and $\omega\circ\eta_2'=\eta_2$, that is, $\psi^{\conj}(\eta_1,\eta_2')=(\eta_1,\eta_2)$.
\end{proof}

We now obtain from Propositions~\ref{prop_cov_conj} and~\ref{prop_R_asymptotics} that for $\alpha\sim\Unif(\Hom(\FF,S_n))$, as $n\to\infty$,
\begin{equation}\label{eq_cov_conj_asymp}
    \Cov(\fix(\alpha(H_1)),\ldots,\fix(\alpha(H_k)))=\sum_{\substack{(\eta_1,\eta_2)\in\Decompalg(\eta)\\\eta_1\colon\Gamma\to\Sigma,\ |\Sigma|<k}}n^{\chi(\Sigma)}\prn*{1+O\prn*{n^{-1}}}.
\end{equation}

This inspires the following definition, which is analogous to \cite[Definition 6.1]{HP23}.

\begin{definition}\label{def_sep_conj}
    Let $H_1,\ldots,H_k\le\FF$ be non-trivial finitely generated subgroups, and let $\eta$ be the unique morphism from $\Gamma=\{H_1^{\FF},\ldots,H_k^{\FF}\}$ to $\Omega=\{\FF^{\FF}\}$.
    The \textbf{conjugacy separation rank} of $H_1,\ldots,H_k$ is
    \begin{equation}\label{eq_def_sep_conj}
        \sep^{\conj}(H_1,\ldots,H_k)\defeq\min\braces*{1-\chi(\Sigma)\;\middle|\;(\eta_1,\eta_2)\in\Decompalg(\eta),\ \eta_1\colon\Gamma\to\Sigma,\ |\Sigma|<k},
    \end{equation}
    where the minimum of the empty set is $\infty$, and $\CritSep^{\conj}(H_1,\ldots,H_k)$ denotes the set of the $(\eta_1,\eta_2)\in\Decompalg(\eta)$, with $\eta_1\colon\Gamma\to\Sigma$ and $|\Sigma|<k$, that achieve this minimum.
\end{definition}

As a reminder, if $\Sigma=\{J^{\FF}\}$, then $1-\chi(\Sigma)=\rk(J)$.

\begin{proof}[Proof of Theorem~\ref{thm_conj_quantitative}]
    If $\sep^{\conj}(H_1,\ldots,H_k)=\infty$, then the sum in \eqref{eq_cov_conj_asymp} is empty, and both sides of the formula in Theorem~\ref{thm_conj_quantitative} vanish.

    Otherwise, $\CritSep^{\conj}(H_1,\ldots,H_k)\ne\emptyset$.
    Every $(\eta_1,\eta_2)\in\CritSep^{\conj}(H_1,\ldots,H_k)$ with $\eta_1\colon\Gamma\to\Sigma$ satisfies $1-\chi(\Sigma)=\sep^{\conj}(H_1,\ldots,H_k)$.
    Every other $(\eta_1,\eta_2)$ in the sum in \eqref{eq_cov_conj_asymp}, with $\eta_1\colon\Gamma\to\Sigma$, satisfies $\chi(\Sigma)\le-\sep^{\conj}(H_1,\ldots,H_k)$.
    Hence, by \eqref{eq_cov_conj_asymp}, and as $\Decompalg(\eta)$ is finite, the formula in Theorem~\ref{thm_conj_quantitative} holds.
\end{proof}

\begin{remark}\label{rem_sep_conj_letters}
    For new letters $t_1,\ldots,t_k$, we have
    \[
        \sep^{\conj}(H_1,\ldots,H_k)=\sep(t_1H_1t_1^{-1},\ldots,t_kH_kt_k^{-1})-k+1,
    \]
    where the subgroups $t_iH_it_i^{-1}$ are in the free group $\FF*\inner{t_1,\ldots,t_k}$.

    Indeed, let $\alpha\sim\Unif(\Hom(\FF*\inner{t_1,\ldots,t_k},S_n))$ for $n\in\Z_{\ge1}$.
    For every $i\le k$, we have $\alpha(t_iH_it_i^{-1}).1=\{1\}$ if and only if $\alpha(H_i)$ fixes the point $\alpha(t_i)^{-1}.1$.
    These $k$ points are independent, uniformly random in $\{1,\ldots,n\}$, and independent of $\alpha|_{\FF}$.
    Hence, conditioned on $\alpha|_{\FF}$, the $k$ events $\alpha(t_iH_it_i^{-1}).1=\{1\}$ are independent, with probabilities $\frac1n\fix(\alpha(H_i))$. Therefore
    \[
        \Cov(\{\alpha(t_iH_it_i^{-1}).1=\{1\}\}_{i=1}^k)=n^{-k}\Cov(\fix(\alpha(H_1)),\ldots,\fix(\alpha(H_k))),
    \]
    and the formula follows by comparing the exponents of $n$ in Theorems~\ref{main_quantitative_thm} and~\ref{thm_conj_quantitative}.
    This formula was found using AI, and we do not use it in this paper.
\end{remark}

We now prove that $\sep^{\conj}(H_1,\ldots,H_k)=\infty$ if and only if $H_1,\ldots,H_k$ are conjugate into freely separated subgroups, which is Corollary~\ref{cor_conj_infinite} below.

\begin{lemma}\label{lemma_closure_conj}
    Let $J\le\FF$ be a non-trivial finitely generated subgroup, and let $\zeta\colon\Gamma\to\{J^{\FF}\}$ be a morphism, given by cosets $Ju_1,\ldots,Ju_k$.
    Then $u_1H_1u_1^{-1},\ldots,u_kH_ku_k^{-1}$ are conjugate in $J$ into freely separated subgroups of $J$ if and only if $\abs{\cl_\zeta(\Gamma)}=k$.
\end{lemma}

\begin{proof}
    Assume that $\abs{\cl_\zeta(\Gamma)}=k$, and let $\zeta=\zeta_2\circ\zeta_1$ be the algebraic--free decomposition of $\zeta$, with $\zeta_1\colon\Gamma\to\cl_\zeta(\Gamma)$.
    By Proposition~\ref{prop_free_alg}(\ref{item_alg_surjective}), the map $\bar\zeta_1$ is surjective, and hence bijective.
    After reordering the elements of $\cl_\zeta(\Gamma)$, we have $\cl_\zeta(\Gamma)=\{K_1^{\FF},\ldots,K_k^{\FF}\}$ and $\zeta_1=(\mathrm{id},(K_iv_i)_{i=1}^k)$.
    As $\zeta_2$ is free, it is given by cosets $Jt_1,\ldots,Jt_k$ with $t_1K_1t_1^{-1}*\cdots*t_kK_kt_k^{-1}\leff J$.

    For every $i\le k$, we have $Jt_iv_i=Ju_i$, by Definition~\ref{def_morphism}. Let $j_i\in J$ satisfy $t_iv_i=j_iu_i$. Then
    \[
        j_i\prn*{u_iH_iu_i^{-1}}j_i^{-1}=t_i\prn*{v_iH_iv_i^{-1}}t_i^{-1}\le t_iK_it_i^{-1}.
    \]
    Therefore $u_1H_1u_1^{-1},\ldots,u_kH_ku_k^{-1}$ are conjugate in $J$ into freely separated subgroups of $J$.

    Conversely, let $J=P_1*\cdots*P_k$ with $j_iu_iH_iu_i^{-1}j_i^{-1}\le P_i$ for some $j_i\in J$, for every $i\le k$.
    We construct the algebraic--free decomposition of $\zeta$ explicitly.
    For every $i\le k$, denote $H_i'\defeq j_iu_iH_iu_i^{-1}j_i^{-1}$ and $K_i\defeq\cl_{P_i}(H_i')$, so that $H_i'\lealg K_i\leff P_i$.
    Denote $\Sigma\defeq\{K_1^{\FF},\ldots,K_k^{\FF}\}$ and $\zeta_1\defeq(\mathrm{id},(K_ij_iu_i)_{i=1}^k)\colon\Gamma\to\Sigma$, and let $\zeta_2\colon\Sigma\to\{J^{\FF}\}$ be the morphism given by the cosets $J,\ldots,J$.
    Then $\zeta=\zeta_2\circ\zeta_1$, as $Jj_iu_i=Ju_i$ for every $i\le k$.

    The morphism $\zeta_2$ is free, as $K_1*\cdots*K_k\leff P_1*\cdots*P_k=J$.
    To show that $\zeta_1$ is algebraic, by Observation~\ref{obs_componentwise}, it suffices to show that for every $i\le k$, the morphism $\{H_i^{\FF}\}\to\{K_i^{\FF}\}$ given by the coset $K_ij_iu_i$ is algebraic.
    It is the composition of the isomorphism $\{H_i^{\FF}\}\to\{H_i'^{\FF}\}$ given by the coset $H_i'j_iu_i$ with $\iota_{H_i',K_i}$, which is algebraic by Observation~\ref{obs_iota}, as $H_i'\lealg K_i$.

    Hence $\zeta=\zeta_2\circ\zeta_1$ is the algebraic--free decomposition of $\zeta$, and $\abs{\cl_\zeta(\Gamma)}=|\Sigma|=k$.
\end{proof}

\begin{corollary}\label{cor_conj_infinite}
    The conjugacy separation rank $\sep^{\conj}(H_1,\ldots,H_k)$ is $\infty$ if and only if $H_1,\ldots,H_k$ are conjugate into freely separated subgroups.
\end{corollary}

\begin{proof}
    By Lemma~\ref{lemma_closure_conj} for $\zeta=\eta$, with $J=\FF$ and $u_1=\cdots=u_k=1$, the subgroups $H_1,\ldots,H_k$ are conjugate into freely separated subgroups if and only if $\abs{\cl_\eta(\Gamma)}=k$.

    Let $\eta=\eta_2\circ\eta_1$ be the algebraic--free decomposition of $\eta$, with $\eta_1\colon\Gamma\to\cl_\eta(\Gamma)$.
    Then $(\eta_1,\eta_2)\in\Decompalg(\eta)$.
    Hence, if $\sep^{\conj}(H_1,\ldots,H_k)=\infty$, then $\abs{\cl_\eta(\Gamma)}=k$, by the definition \eqref{eq_def_sep_conj}.

    Conversely, assume that $\abs{\cl_\eta(\Gamma)}=k$, and let $(\eta_1',\eta_2')\in\Decompalg(\eta)$, with $\eta_1'\colon\Gamma\to\Sigma'$.
    By Proposition~\ref{prop_free_alg}(\ref{item_alg_universal}), $\eta_1=\theta\circ\eta_1'$ for a morphism $\theta\colon\Sigma'\to\cl_\eta(\Gamma)$.
    Hence $\bar\theta\circ\bar\eta_1'=\bar\eta_1$, which is surjective, by Proposition~\ref{prop_free_alg}(\ref{item_alg_surjective}), so $|\Sigma'|\ge\abs{\cl_\eta(\Gamma)}=k$.
    Therefore $\sep^{\conj}(H_1,\ldots,H_k)=\infty$, by the definition \eqref{eq_def_sep_conj}.
\end{proof}

We now prove Propositions~\ref{prop_sep_conj_words} and~\ref{prop_sep_conj_two}.
For a non-empty $S\subseteq\{1,\ldots,k\}$, denote $\Gamma_S\defeq\{H_i^{\FF}\mid i\in S\}$. We use Lemma~\ref{lemma_closure_conj} also for these multisets.

\begin{proof}[Proof of Proposition~\ref{prop_sep_conj_words}]
    Let $H_i=\inner{w_i}$ for every $i\le k$.
    We first show that in the definition \eqref{eq_def_sep_conj} of $\sep^{\conj}$, it suffices to consider morphisms that are the identity outside $\Gamma_S$ for some $S$, and map $\Gamma_S$ to one element:
    \begin{equation}\label{eq_sep_conj_one}
        \sep^{\conj}(H_1,\ldots,H_k)=\min\braces*{\rk(K)\;\middle|\;
        \begin{array}{l}
            K\le\FF\textup{ and }S\subseteq\{1,\ldots,k\}\textup{ with }|S|\ge2,\\
            \textup{and there is an algebraic morphism }\Gamma_S\to\{K^{\FF}\}
        \end{array}}.
    \end{equation}

    To show that the minimum in \eqref{eq_sep_conj_one} is at most $\sep^{\conj}(H_1,\ldots,H_k)$, let $(\eta_1,\eta_2)\in\Decompalg(\eta)$ with $\eta_1\colon\Gamma\to\Sigma=\{K_1^{\FF},\ldots,K_r^{\FF}\}$ and $r<k$.
    There is $a\le r$ such that $S\defeq\bar\eta_1^{-1}(a)$ has at least two elements.
    By Observation~\ref{obs_componentwise}, the morphism $\Gamma_S\to\{K_a^{\FF}\}$ given by the cosets of $\eta_1$ at the indices $i\in S$ is algebraic.
    As $\rk(K_b)\ge1$ for every $b\le r$, we have $\rk(K_a)\le\rk(K_a)+\sum_{b\ne a}(\rk(K_b)-1)=1-\chi(\Sigma)$, as needed.

    To show that $\sep^{\conj}(H_1,\ldots,H_k)$ is at most the minimum in \eqref{eq_sep_conj_one}, let $\sigma\colon\Gamma_S\to\{K^{\FF}\}$ be an algebraic morphism with $|S|\ge2$.
    Let $\Sigma$ be the multiset that consists of $K^{\FF}$ and of the $H_i^{\FF}$ for $i\notin S$, and let $\eta_1\colon\Gamma\to\Sigma$ be the morphism that maps the elements $H_i^{\FF}$ for $i\in S$ by $\sigma$, and every other element $H_i^{\FF}$ to itself by the identity.
    By Observation~\ref{obs_componentwise}, $\eta_1$ is algebraic, as $\sigma$ is algebraic and, by Proposition~\ref{prop_free_alg}(\ref{item_comp_free}), so are the identity morphisms.
    Moreover, $|\Sigma|=1+k-|S|<k$, and $1-\chi(\Sigma)=\rk(K)$, as $\rk(H_i)=1$ for every $i\notin S$.
    Hence $\sep^{\conj}(H_1,\ldots,H_k)\le\rk(K)$, by the definition \eqref{eq_def_sep_conj}.

    It remains to show that the minima in \eqref{eq_sep_conj_one} and \eqref{eq_sep_conj_words} are equal, by two inequalities.

    First, we show that the minimum in \eqref{eq_sep_conj_words} is at most the minimum in \eqref{eq_sep_conj_one}. Let $\sigma\colon\Gamma_S\to\{K^{\FF}\}$ be an algebraic morphism with $|S|\ge2$, given by cosets $Kg_i$ for $i\in S$.
    As $\sigma$ is algebraic, $\abs{\cl_\sigma(\Gamma_S)}=|\{K^{\FF}\}|=1<|S|$.
    Hence, by Lemma~\ref{lemma_closure_conj} for $\sigma$, the subgroups $g_iH_ig_i^{-1}=\inner{g_iw_ig_i^{-1}}$, for $i\in S$, are not conjugate in $K$ into freely separated subgroups of $K$.
    That is, $J=K$, $S$ and the elements $g_i$ satisfy the condition in \eqref{eq_sep_conj_words}.

    Second, we show that the minimum in \eqref{eq_sep_conj_one} is at most the minimum in \eqref{eq_sep_conj_words}. Let $J\le\FF$, $S\subseteq\{1,\ldots,k\}$ and $g_i\in\FF$, for $i\in S$, satisfy the condition in \eqref{eq_sep_conj_words}, with $\rk(J)<\infty$.
    We find an algebraic morphism $\Gamma_{S'}\to\{K^{\FF}\}$ with $|S'|\ge2$ and $\rk(K)\le\rk(J)$.
    The subgroup $J$ is non-trivial, as $1\ne g_iw_ig_i^{-1}\in J$ for $i\in S$.
    Let $\zeta\colon\Gamma_S\to\{J^{\FF}\}$ be the morphism given by the cosets $Jg_i$ for $i\in S$, and let $\zeta=\zeta_2\circ\zeta_1$ be its algebraic--free decomposition, with $\zeta_1\colon\Gamma_S\to\cl_\zeta(\Gamma_S)=\{K_1^{\FF},\ldots,K_r^{\FF}\}$.

    By the condition in \eqref{eq_sep_conj_words} and Lemma~\ref{lemma_closure_conj}, $r\ne|S|$, so $r<|S|$, by Proposition~\ref{prop_free_alg}(\ref{item_alg_surjective}).
    Hence there is $a\le r$ such that $S'\defeq\bar\zeta_1^{-1}(a)$ has at least two elements.
    By Observation~\ref{obs_componentwise}, the morphism $\Gamma_{S'}\to\{K_a^{\FF}\}$ given by the cosets of $\zeta_1$ at the indices $i\in S'$ is algebraic.
    As $\zeta_2$ is free, a conjugate of $K_a$ is a free factor of $J$, so $\rk(K_a)\le\rk(J)$.
\end{proof}

In the rest of this appendix, let $k=2$, so that $\Gamma=\{H_1^{\FF},H_2^{\FF}\}$.
To prove Proposition~\ref{prop_sep_conj_two}, we describe the morphisms from $\Gamma$ to multisets with one element by pairs $(J,Ju)$ of a finitely generated subgroup $J\le\FF$ and a coset $Ju\in J\backslash\FF$ with $H_1\le J$ and $uH_2u^{-1}\le J$.
For such a pair, denote by $\zeta_{J,Ju}\colon\Gamma\to\{J^{\FF}\}$ the morphism given by the cosets $J$ and $Ju$.

\begin{observation}\label{obs_pairs}
    For every morphism $\zeta$ from $\Gamma$ to a multiset with one element, there is a unique pair $(J,Ju)$ with $\zeta_{J,Ju}=\theta\circ\zeta$ for an isomorphism $\theta$.
\end{observation}

\begin{proof}
    Let $\zeta\colon\Gamma\to\{K^{\FF}\}$ be given by the cosets $Kv_1$ and $Kv_2$, and let $(J,Ju)$ be a pair as above.
    By Observation~\ref{obs_iso}, the isomorphisms $\theta\colon\{K^{\FF}\}\to\{J^{\FF}\}$ are given by the cosets $Jg$ with $gKg^{-1}=J$.
    The composition $\theta\circ\zeta$ is given by the cosets $Jgv_1$ and $Jgv_2$, so $\zeta_{J,Ju}=\theta\circ\zeta$ if and only if $gv_1\in J$ and $Jgv_2=Ju$.

    In this case, $J=(gv_1)^{-1}J(gv_1)=v_1^{-1}Kv_1$ and $Ju=J(gv_1)v_1^{-1}v_2=Jv_1^{-1}v_2$, so $\zeta$ determines the pair $(J,Ju)$.
    Conversely, for $J=v_1^{-1}Kv_1$ and $u=v_1^{-1}v_2$, these conditions hold with $g=v_1^{-1}$.
\end{proof}

\begin{proof}[Proof of Proposition~\ref{prop_sep_conj_two}]
    In \eqref{eq_sep_conj_two}, replacing $u$ by $ju$, for $j\in J$, preserves the condition, as $j(uH_2u^{-1})j^{-1}$ is conjugate in $J$ to $uH_2u^{-1}$.

    As $k=2$, the minimum in the definition \eqref{eq_def_sep_conj} of $\sep^{\conj}(H_1,H_2)$ is over the $(\eta_1,\eta_2)\in\Decompalg(\eta)$ with $\eta_1\colon\Gamma\to\Sigma$ and $|\Sigma|=1$.
    By Observation~\ref{obs_pairs}, they correspond bijectively to the pairs $(J,Ju)$ for which $\zeta_{J,Ju}$ is algebraic, and $1-\chi(\Sigma)=\rk(J)$ for the corresponding pair.
    Hence $\sep^{\conj}(H_1,H_2)$ is the minimum of $\rk(J)$ over the pairs $(J,Ju)$ for which $\zeta_{J,Ju}$ is algebraic, and $\abs*{\CritSep^{\conj}(H_1,H_2)}$ is the number of these pairs that achieve this minimum.

    We show that $\sep^{\conj}(H_1,H_2)$ equals the minimum in \eqref{eq_sep_conj_two} by proving two inequalities.
    By Lemma~\ref{lemma_closure_conj} and Proposition~\ref{prop_free_alg}(\ref{item_alg_surjective}), a pair $(J,Ju)$ satisfies the condition in \eqref{eq_sep_conj_two} if and only if $\abs{\cl_{\zeta_{J,Ju}}(\Gamma)}=1$.

    First, we show that the minimum in \eqref{eq_sep_conj_two} is at most $\sep^{\conj}(H_1,H_2)$. Let $(J,Ju)$ be a pair for which $\zeta_{J,Ju}$ is algebraic.
    Then $\cl_{\zeta_{J,Ju}}(\Gamma)=\{J^{\FF}\}$ has one element, so $(J,Ju)$ satisfies the condition in \eqref{eq_sep_conj_two}.

    Second, we show that $\sep^{\conj}(H_1,H_2)$ is at most the minimum in \eqref{eq_sep_conj_two}. Let $(J,Ju)$ be a pair that satisfies the condition in \eqref{eq_sep_conj_two}.
    Then $\cl_{\zeta_{J,Ju}}(\Gamma)=\{K^{\FF}\}$ for a subgroup $K\le\FF$.
    Let $\zeta_{J,Ju}=\zeta_2\circ\zeta_1$ be the algebraic--free decomposition of $\zeta_{J,Ju}$, with $\zeta_1\colon\Gamma\to\{K^{\FF}\}$ algebraic and $\zeta_2\colon\{K^{\FF}\}\to\{J^{\FF}\}$ free.
    As $\zeta_1$ is algebraic, $\sep^{\conj}(H_1,H_2)\le\rk(K)$, by the definition \eqref{eq_def_sep_conj}.
    As $\zeta_2$ is free, a conjugate of $K$ is a free factor of $J$, so $\rk(K)\le\rk(J)$.
    Therefore $\sep^{\conj}(H_1,H_2)\le\rk(J)$.

    Finally, we compute $\abs*{\CritSep^{\conj}(H_1,H_2)}$.
    It suffices to show that, for a pair $(J,Ju)$ with $\rk(J)=\sep^{\conj}(H_1,H_2)$, the morphism $\zeta_{J,Ju}$ is algebraic if and only if $(J,Ju)$ satisfies the condition in \eqref{eq_sep_conj_two}.
    By the proof of the first inequality, one implication holds.
    Conversely, if $(J,Ju)$ satisfies this condition, then, in the notation of the previous paragraph, $\rk(K)=\rk(J)$.
    Hence the free factor of $J$ that is conjugate to $K$ is equal to $J$, and $\zeta_2$ is an isomorphism, by Observation~\ref{obs_iso}.
    Therefore $\zeta_{J,Ju}=\zeta_2\circ\zeta_1$ is algebraic.
\end{proof}

\input{appendix_cumulants}

\printbibliography

\end{document}

%% file: appendix_cumulants.tex
\providecommand{\Part}{\mathscr{P}} %
\section{Joint cumulants}\label{app_cumulants}

Let $H_1,\ldots,H_k\le\FF$ be non-trivial finitely generated subgroups, and let $\eta$ be the unique morphism from $\Gamma\defeq\{H_1^{\FF},\ldots,H_k^{\FF}\}$ to $\Omega\defeq\{\FF^{\FF}\}$, as in Appendix~\ref{app_conj}.

The covariance in Definition~\ref{def_cov} uses two partitions of $\{1,\ldots,k\}$: the partition with one block, and the partition into singletons.
The joint cumulant, defined below, uses all the partitions.
We show in Proposition~\ref{prop_cumulant} that the joint cumulant of $\fix(\alpha(H_1)),\ldots,\fix(\alpha(H_k))$, for $\alpha\sim\Unif(\Hom(\FF,S_n))$, is the sum of $\RR_{\eta_1}(n)$ over the $(\eta_1,\eta_2)\in\Decompalg(\eta)$ with $\eta_1\colon\Gamma\to\Sigma$ and $|\Sigma|=1$, that is, for which the multi core graph of $\Sigma$ is connected.
In Theorem~\ref{thm_cumulant}, we deduce its leading term, and when it vanishes, and then we prove Theorem~\ref{thm_cumulant_intro}.

\subsubsection*{Joint cumulants of numbers of fixed points}

Denote by $\Part(k)$ the set of partitions of $\{1,\ldots,k\}$, and denote by $\abs{\nu}$ the number of blocks of $\nu\in\Part(k)$.
For $\rho,\nu\in\Part(k)$, denote $\rho\le\nu$ if every block of $\rho$ is contained in a block of $\nu$.

\begin{definition}[{\cite[(1.5) and (2.3)]{Fer13}}]\label{def_cumulant}
    The \textbf{joint cumulant} of real random variables $X_1,\ldots,X_k$ with finite moments of all orders is
    \[
        \kappa(X_1,\ldots,X_k)\defeq\sum_{\nu\in\Part(k)}(-1)^{\abs{\nu}-1}(\abs{\nu}-1)!\prod_{B\in\nu}\E\brackets*{\prod_{i\in B}X_i}.
    \]
    The \textbf{$k$-th cumulant} of a random variable $X$ is $\kappa_k(X)\defeq\kappa(X,\ldots,X)$.
\end{definition}

For example, $\kappa(X_1)=\E[X_1]$, and if $k\in\{2,3\}$, then $\kappa(X_1,\ldots,X_k)=\E\brackets*{\prod_{i=1}^k(X_i-\E[X_i])}$.
The joint cumulant is multilinear.
By \cite[Section 1.3]{Fer13}, if the tuples $(X_i)_{i\in S}$ and $(X_i)_{i\notin S}$ are independent for some non-empty $S\subsetneq\{1,\ldots,k\}$, then $\kappa(X_1,\ldots,X_k)=0$.

By M\"obius inversion, and by the formula \cite[(1.5)]{Fer13} for the M\"obius function of $\Part(k)$,
\begin{equation}\label{eq_moebius}
    \sum_{\nu\in\Part(k)}(-1)^{\abs{\nu}-1}(\abs{\nu}-1)!\sum_{\rho\le\nu}f(\rho)=f(\{\{1,\ldots,k\}\})\qquad\text{for every }f\colon\Part(k)\to\R\!.
\end{equation}

For the unitary groups, P\u{a}unescu and R\u{a}dulescu \cite[Theorem 8.19]{PR26} proved an analogue of the following proposition, for the joint cumulants of the traces of words in two letters.

\begin{proposition}\label{prop_cumulant}
    For every $n\in\Z_{\ge1}$ and $\alpha\sim\Unif(\Hom(\FF,S_n))$,
    \[
        \kappa\prn*{\fix(\alpha(H_1)),\ldots,\fix(\alpha(H_k))}=\sum_{\substack{(\eta_1,\eta_2)\in\Decompalg(\eta)\\\eta_1\colon\Gamma\to\Sigma,\ \abs{\Sigma}=1}}\RR_{\eta_1}(n).
    \]
\end{proposition}

\begin{proof}
    For an algebraic morphism $\eta_1\colon\Gamma\to\Sigma$, denote by $\ker\bar\eta_1\in\Part(k)$ the partition into the fibres of $\bar\eta_1$, which is surjective, by Proposition~\ref{prop_free_alg}(\ref{item_alg_surjective}), so $\abs{\ker\bar\eta_1}=\abs{\Sigma}$.
    For $\rho\in\Part(k)$, let $f(\rho)$ be the sum of $\RR_{\eta_1}(n)$ over the $(\eta_1,\eta_2)\in\Decompalg(\eta)$ with $\ker\bar\eta_1=\rho$.
    We need to show that the joint cumulant is $f(\{\{1,\ldots,k\}\})$.

    Let $\nu\in\Part(k)$.
    Denote by $\Omega^\nu$ the multiset with $\abs{\nu}$ copies of $\FF^{\FF}$, indexed by the blocks of $\nu$, and let $\eta^\nu\colon\Gamma\to\Omega^\nu$ be the morphism for which $\bar\eta^\nu(i)$ is the block of $i$, for every $i\le k$.
    By the definition \eqref{eq_def_Phi_eta} of $\Phi_{\eta^\nu}$, with independent copies of $\alpha$ for the blocks of $\nu$, and by Lemma~\ref{lemma_R_all},
    \[
        \prod_{B\in\nu}\E\brackets*{\prod_{i\in B}\fix(\alpha(H_i))}=\Phi_{\eta^\nu}(n)=\sum_{(\eta_1,\eta_2)\in\Decompalg(\eta^\nu)}\RR_{\eta_1}(n).
    \]

    Let $\eta_1\colon\Gamma\to\Sigma$ be an algebraic morphism.
    As $\FF\backslash\FF$ has one element, there is a morphism $\eta_2\colon\Sigma\to\Omega^\nu$ with $\eta_2\circ\eta_1=\eta^\nu$ if and only if $\bar\eta^\nu$ is constant on the fibres of $\bar\eta_1$, that is, if and only if $\ker\bar\eta_1\le\nu$.
    By Proposition~\ref{prop_free_alg}(\ref{item_alg_surjective}), $\eta_2$ is unique.
    Hence the elements of $\Decompalg(\eta^\nu)$ have the same $\eta_1$ as the elements of $\Decompalg(\eta)$ with $\ker\bar\eta_1\le\nu$, and $\Phi_{\eta^\nu}(n)=\sum_{\rho\le\nu}f(\rho)$.
    Therefore, by Definition~\ref{def_cumulant} and the identity \eqref{eq_moebius}, the joint cumulant is $f(\{\{1,\ldots,k\}\})$.
\end{proof}

For $n\in\Z_{\ge1}$, let $\alpha\sim\Unif(\Hom(\FF,S_n))$, and denote
\[
    \kappa_\eta(n)\defeq\kappa\prn*{\fix(\alpha(H_1)),\ldots,\fix(\alpha(H_k))}.
\]

The following lemma is analogous to Lemma~\ref{lemma_closure_conj}.

\begin{lemma}\label{lemma_closure_split}
    Let $J\le\FF$ be a non-trivial finitely generated subgroup, and let $\zeta\colon\Gamma\to\{J^{\FF}\}$ be a morphism, given by cosets $Jg_1,\ldots,Jg_k$.
    Then $\abs{\cl_\zeta(\Gamma)}\ge2$ if and only if there is a free decomposition $J=J_1*J_2$ and a non-empty $S\subsetneq\{1,\ldots,k\}$ such that $g_iH_ig_i^{-1}$ is conjugate in $J$ into $J_1$ for every $i\in S$, and into $J_2$ for every $i\notin S$.
\end{lemma}

\begin{proof}
    Let $\zeta=\zeta_2\circ\zeta_1$ be the algebraic--free decomposition of $\zeta$, and denote $\cl_\zeta(\Gamma)=\{K_1^{\FF},\ldots,K_s^{\FF}\}$.

    Assume that $s\ge2$.
    As $\zeta_2$ is free, it is given by cosets $Jt_1,\ldots,Jt_s$ with $J=t_1K_1t_1^{-1}*\cdots*t_sK_st_s^{-1}*C$ for some $C\le J$.
    Let $J_1\defeq t_1K_1t_1^{-1}$, let $J_2$ be the free product of the other factors, and let $S\defeq\bar\zeta_1^{-1}(1)$.
    As in the proof of Lemma~\ref{lemma_closure_conj}, for every $i\le k$ and $a\defeq\bar\zeta_1(i)$, the subgroup $g_iH_ig_i^{-1}$ is conjugate in $J$ into $t_aK_at_a^{-1}$.
    By Proposition~\ref{prop_free_alg}(\ref{item_alg_surjective}), $\bar\zeta_1$ is surjective, so $S$ is a non-empty proper subset of $\{1,\ldots,k\}$.

    Conversely, let $J_1$, $J_2$ and $S$ be as in the lemma.
    For every $i\le k$, let $j_i\in J$ satisfy $j_ig_iH_ig_i^{-1}j_i^{-1}\le J_1$ if $i\in S$, and $j_ig_iH_ig_i^{-1}j_i^{-1}\le J_2$ if $i\notin S$.
    Let $\zeta'\colon\Gamma\to\{J_1^{\FF},J_2^{\FF}\}$ be the morphism with $\bar\zeta'^{-1}(1)=S$ and the cosets $J_{\bar\zeta'(i)}j_ig_i$ for $i\le k$, and let $\theta\colon\{J_1^{\FF},J_2^{\FF}\}\to\{J^{\FF}\}$ be the morphism given by the cosets $J$ and $J$.
    Then $\zeta=\theta\circ\zeta'$, as $Jj_ig_i=Jg_i$ for every $i\le k$, and $\theta$ is free, by Definition~\ref{def_free_alg}, as $J=J_1*J_2$.

    Let $\zeta'=\zeta'_2\circ\zeta'_1$ be the algebraic--free decomposition of $\zeta'$.
    By Proposition~\ref{prop_free_alg}(\ref{item_comp_free}), $\theta\circ\zeta'_2$ is free, so $\zeta=(\theta\circ\zeta'_2)\circ\zeta'_1$ is the algebraic--free decomposition of $\zeta$, and $\abs{\cl_\zeta(\Gamma)}=\abs{\cl_{\zeta'}(\Gamma)}$.
    As $\bar\zeta'_2\circ\bar\zeta'_1=\bar\zeta'$ is surjective, $\abs{\cl_{\zeta'}(\Gamma)}\ge2$.
\end{proof}

\begin{theorem}\label{thm_cumulant}
    Let $r$ be the minimum of $\rk(K)$ over the $(\eta_1,\eta_2)\in\Decompalg(\eta)$ with $\eta_1\colon\Gamma\to\{K^{\FF}\}$ for some $K\le\FF$, where the minimum of the empty set is $\infty$, and let $c$ be the number of these $(\eta_1,\eta_2)$ that achieve the minimum.
    Then, as $n\to\infty$,
    \begin{equation}\label{eq_cumulant_asymp}
        \kappa_\eta(n)=c\cdot n^{1-r}\cdot\prn*{1+O\prn*{n^{-1}}},
    \end{equation}
    where $n^{1-\infty}\defeq0$.
    Moreover, the following claims are equivalent:
    \begin{enumerate}
        \item \label{item_cum_closure} The algebraic closure of $\Gamma$ along $\eta$ is disconnected, that is, $\abs{\cl_\eta(\Gamma)}\ge2$.
        \item \label{item_cum_split} There are a free decomposition $\FF=J_1*J_2$ and a non-empty $S\subsetneq\{1,\ldots,k\}$ such that $H_i$ is conjugate into $J_1$ for every $i\in S$, and into $J_2$ for every $i\notin S$.
        \item \label{item_cum_zero} For every $n\in\Z_{\ge1}$, we have $\kappa_\eta(n)=0$.
        \item \label{item_cum_nonpos} For infinitely many $n\in\Z_{\ge1}$, we have $\kappa_\eta(n)\le0$.
    \end{enumerate}
\end{theorem}

\begin{proof}
    By Propositions~\ref{prop_cumulant} and~\ref{prop_R_asymptotics}, $\kappa_\eta(n)$ is the sum of $n^{1-\rk(K)}(1+O(n^{-1}))$ over the $(\eta_1,\eta_2)\in\Decompalg(\eta)$ with $\eta_1\colon\Gamma\to\{K^{\FF}\}$.
    The formula \eqref{eq_cumulant_asymp} follows, as $\Decompalg(\eta)$ is finite.

    (\ref{item_cum_closure})$\iff$(\ref{item_cum_split}) This is Lemma~\ref{lemma_closure_split} for $\zeta=\eta$, with $J=\FF$ and $g_1=\cdots=g_k=1$.

    (\ref{item_cum_split})$\implies$(\ref{item_cum_zero}) The restrictions of $\alpha$ to $J_1$ and to $J_2$ are independent, and $\fix$ is invariant under conjugation.
    Hence the tuples $(\fix(\alpha(H_i)))_{i\in S}$ and $(\fix(\alpha(H_i)))_{i\notin S}$ are independent, and $\kappa_\eta(n)=0$, by \cite[Section 1.3]{Fer13}.

    (\ref{item_cum_zero})$\implies$(\ref{item_cum_nonpos}) This is evident.

    (\ref{item_cum_nonpos})$\implies$(\ref{item_cum_closure}) By the formula \eqref{eq_cumulant_asymp}, $c=0$, as otherwise $\kappa_\eta(n)>0$ for every large enough $n$.
    Hence no algebraic morphism from $\Gamma$ has a codomain with one element.
    As the morphism $\Gamma\to\cl_\eta(\Gamma)$ in the algebraic--free decomposition of $\eta$ is algebraic, $\abs{\cl_\eta(\Gamma)}\ge2$.
\end{proof}

\begin{proof}[Proof of Theorem~\ref{thm_cumulant_intro}]
    By the proof of Observation~\ref{obs_pairs}, which is the case $k=2$, for every morphism from $\Gamma$ to a multiset with one element, there is a unique tuple $(J,Jg_2,\ldots,Jg_k)$ that satisfies (\ref{item_tuple_conj}) in Theorem~\ref{thm_cumulant_intro}, such that the composition of the morphism with some isomorphism is the morphism to $\{J^{\FF}\}$ given by the cosets $J,Jg_2,\ldots,Jg_k$.
    Hence, by Theorem~\ref{thm_cumulant}, it suffices to show that the tuples that satisfy (\ref{item_tuple_conj}) and (\ref{item_tuple_split}) with the minimal $\rk(J)$ are the tuples of algebraic morphisms with the minimal $\rk(J)$.

    Let $\zeta$ be the morphism of a tuple $(J,Jg_2,\ldots,Jg_k)$ that satisfies (\ref{item_tuple_conj}).
    By Lemma~\ref{lemma_closure_split}, the tuple satisfies (\ref{item_tuple_split}) if and only if $\abs{\cl_\zeta(\Gamma)}=1$.
    This holds if $\zeta$ is algebraic, as then $\cl_\zeta(\Gamma)=\{J^{\FF}\}$.
    Conversely, if $\cl_\zeta(\Gamma)=\{K^{\FF}\}$, then a conjugate of $K$ is a free factor of $J$, so $\rk(K)\le\rk(J)$, with equality only if $\zeta$ is algebraic, by Observation~\ref{obs_iso}.
    The claim follows, as the morphism $\Gamma\to\{K^{\FF}\}$ in the algebraic--free decomposition of $\zeta$ is algebraic.
\end{proof}

By Proposition~\ref{prop_free_alg}(\ref{item_comp_free}) and~(\ref{item_alg_free_decomposition}), the elements of $\cl_\eta(\Gamma)$ form the smallest free factor system of $\FF$ such that every $H_i$ is conjugate into one of its elements.
Handel and Mosher \cite[Fact 1.10]{HM13} called it the \emph{free factor support} of $\{H_1^{\FF},\ldots,H_k^{\FF}\}$.

\subsubsection*{The distribution of the number of fixed points}

Following \cite[Corollary 1.5]{Jai26} and \cite[(2.4)]{shomroni2026probabilistic}, the \textbf{compressed rank} of a finitely generated subgroup $H\le\FF$ is $\overline\pi(H)\defeq\min\{\rk(K)\mid H\le K\le\FF\}$.
In Proposition~\ref{prop_equal}, we take $H_1=\cdots=H_k$.

\begin{proposition}\label{prop_equal}
    Let $H\le\FF$ be a non-trivial finitely generated subgroup.
    For a subgroup $K\le\FF$ of rank $\overline\pi(H)$ that contains $H$, denote by $m_K$ the number of cosets $Kv\in K\backslash\FF$ with $vHv^{-1}\le K$.
    Then, for $\alpha\sim\Unif(\Hom(\FF,S_n))$ and every $k\in\Z_{\ge1}$, as $n\to\infty$,
    \[
        \kappa_k\prn*{\fix(\alpha(H))}=n^{1-\overline\pi(H)}\cdot\Bigl(\sum_Km_K^{k-1}\Bigr)\cdot\prn*{1+O\prn*{n^{-1}}},
    \]
    where $K$ runs over the finitely many such subgroups.
\end{proposition}

\begin{proof}
    We apply Theorem~\ref{thm_cumulant_intro} to $H_1=\cdots=H_k=H$.
    In every tuple there, $\rk(J)\ge\overline\pi(H)$, as $H\le J$.

    We show that every tuple that satisfies (\ref{item_tuple_conj}) with $\rk(J)=\overline\pi(H)$ also satisfies (\ref{item_tuple_split}).
    Otherwise, let $J=J_1*J_2$ and $S$ be as in (\ref{item_tuple_split}).
    Then $J_1$ and $J_2$ contain conjugates of $H$, so $J_2\ne1$, and $\overline\pi(H)\le\rk(J_1)<\rk(J)$, a contradiction.

    Therefore $r=\overline\pi(H)$, and for every subgroup $K$ of rank $r$ that contains $H$, there are $m_K^{k-1}$ tuples with $J=K$.
    Hence $C=\sum_Km_K^{k-1}$.
\end{proof}

\begin{remark}\label{remark_nica}
    By a theorem of Nica \cite{Nic94} (see \cite[Corollary 1.7]{PZ24}), $\fix(\alpha(w))$ converges in distribution as $n\to\infty$, for every non-trivial $w\in\FF$.
    By Proposition~\ref{prop_equal}, the proofs of this theorem in \cite[Section 4.3]{LP10} and in \cite[the proof of Theorem 1.5]{PZ24} can be slightly simplified.
    Theorem~\ref{thm_cumulant} also implies the asymptotic independence in \cite[Theorem 1.14]{PZ24}, for free groups.
\end{remark}